\documentclass[12pt,oneside,reqno]{amsart}

\usepackage[T1]{fontenc}
\usepackage[utf8]{inputenc} 
\usepackage{booktabs}
\usepackage{amsmath,amssymb,amsthm,amscd}
\usepackage{mathtools}
\usepackage{mathrsfs}
\usepackage{bm}

\usepackage{graphicx}
\usepackage{tikz}
\usepackage{tikz-cd}
\usepackage[all,cmtip]{xy}
\usetikzlibrary{arrows.meta,calc}
\usepackage{enumitem}
\usepackage[margin=2.8cm]{geometry}

\usepackage[
  colorlinks=true,
  linkcolor=black,
  citecolor=black,
  urlcolor=black
]{hyperref}

\usepackage[square,numbers]{natbib}
\usepackage{booktabs}

\DeclareMathOperator{\sn}{sn}
\DeclareMathOperator{\cn}{cn}
\DeclareMathOperator{\dn}{dn}

\DeclareMathOperator{\vlog}{log}

\newcommand{\dc}{\mathrm{dc}}
\newcommand{\slc}{\mathrm{sl}}
\newcommand{\cl}{\mathrm{cl}}

\DeclareUnicodeCharacter{00A0}{ }

\theoremstyle{plain}
\newtheorem{theorem}{Theorem}[section]
\newtheorem{proposition}[theorem]{Proposition}
\newtheorem{lemma}[theorem]{Lemma}
\newtheorem{corollary}[theorem]{Corollary}

\theoremstyle{definition}
\newtheorem{definition}[theorem]{Definition}
\newtheorem{example}[theorem]{Example}

\newtheorem{defn}[theorem]{Definition}
\theoremstyle{remark}
\newtheorem{remark}[theorem]{Remark}
\title{A Hyperbolic Kernel, the Lemniscatic Period, and its Modular Avatars}
\author{J.-P. Allouche, R. Gay, A. Sebbar}
\address{Jean-Paul Allouche, CNRS, IMJ-PRG, Sorbonne,
F-75252 Paris Cedex 05, France}
\email{jean-paul.allouche@imj-prg.fr}
\address{Roger Gay, Univ. Bordeaux, IMB, UMR 5251, F-33405 Talence, France}
\email{roger.gay@math.cnrs.fr}
\address{Ahmed Sebbar, Chapman University, One University Drive, Orange, CA 92866, USA}
\address{Univ. Bordeaux, IMB, UMR 5251, F-33405 Talence, France}
\email{sebbar@chapman.edu, ahmed.sebbar@math.u-bordeaux.fr}
\begin{document}

\begin{abstract}

We study the identity
\[
\left(
\int_0^{\pi/2}
\frac{dt}{\sqrt{2-\sin^2 t}}
\right)^2
=
\int_0^\infty
\frac{t\,dt}{\cosh t+\cos t}
\]
which relates an elliptic period to a hyperbolic integral. Since
the left-hand side is equal to $\left(\frac1{\sqrt2}\,
K\!\left(\frac1{\sqrt2}\right)\right)^2$,
the identity expresses the hyperbolic integral in terms of the singular
value \(K(1/\sqrt2)\), the period attached to the lemniscatic elliptic
curve and the complex multiplication point \(\tau=i\).


We prove a family of Kuznetsov-type integral formulas parametrized 
by an elliptic modulus generalizing the above identity: 
for every positive integer \(n\),
\[
\int_0^\infty
\frac{x\,dx}
     {\cos x+\cosh(\sqrt n\,x)}
+
\int_0^\infty
\frac{x\,dx}
     {\cosh x+\cos(\sqrt n\,x)}
=
K[\sqrt n]^2.
\]

Then we show that the same singular period appears in discrete harmonic
analysis through Muckenhoupt's discrete singular transform and the
Gaussian lattice sum
\[
\varphi(x,y)
=
\sum_{(m,n)\neq(0,0)}
\frac{e^{2\pi i(mx+ny)}}{(m+in)^2}.
\]
Its extremal value at the two-torsion point \((1/2,0)\) satisfies
\(
-\varphi\!\left(\frac12,0\right)
=
K\!\left(\frac1{\sqrt2}\right)^2,
\)
and is identified with the special value of Mumford's weight-two
Eisenstein series $\mathcal E_2(i)$,
giving a complex multiplication interpretation of the Muckenhoupt
constant.

Finally, we explain how the same period governs infinite products
associated with the regular paperfolding sequence and generalized
variants. Thus elliptic periods, hyperbolic integrals, discrete 
singular transforms, Eisenstein--Kronecker series, and paperfolding 
products are revealed as different manifestations of a single modular 
quantity attached to the Gaussian elliptic curve.

\end{abstract}

\maketitle


\section{Introduction}

The complete elliptic integral
\[
K(k)
=
\int_0^{\pi/2}
\frac{dt}{\sqrt{1-k^2\sin^2 t}}
\]
occupies a central position in classical analysis, arithmetic geometry,
and the theory of modular forms. Through the work of Legendre, Jacobi,
Abel, and Gauss, elliptic integrals emerged not merely as special
functions but as periods of algebraic curves, intimately connected with
theta functions, modular transformations, and the arithmetic of
elliptic curves.

Among all moduli, the lemniscatic value
\(
k=\frac1{\sqrt2}
\)
is particularly distinguished. The corresponding period
\(
K\!\left(\frac1{\sqrt2}\right)
\)
is attached to the Bernoulli lemniscate, the elliptic curve
\[
y^2=1-x^4,
\]
and the Gaussian field \(\mathbb Q(i)\).
Classically one has
\[
K\!\left(\frac1{\sqrt2}\right)
=
\frac{\pi}{2}\theta_3(i)^2
=
\frac{\Gamma(\frac14)^2}{4\sqrt{\pi}},
\]
revealing deep connections between elliptic integrals, theta
constants, modular forms, and special values of the Gamma function
\cite{Todd1975,Todd}.

It is convenient to introduce the lemniscatic constant
\[
\varpi
=
2\int_0^1
\frac{dt}{\sqrt{1-t^4}},
\]
for which
\[
K\!\left(\frac1{\sqrt2}\right)
=
\frac{\varpi}{\sqrt2}.
\]


The arithmetic significance of this period becomes especially apparent when viewed through the theory of Hecke \(L\)-functions. Let \(\chi_{-4}\) denote the primitive quadratic Dirichlet character modulo \(4\) (so that \(\chi_{-4}(n) = 1\) for \(n \equiv 1 \pmod{4}\), \(\chi_{-4}(n) = -1\) for \(n \equiv 3 \pmod{4}\), and \(\chi_{-4}(n) = 0\) for even \(n\)). The classical Gregory formula 
\[ 
L(\chi_{-4},1) = \sum_{n=0}^{\infty} \frac{(-1)^n}{2n+1} = \frac{\pi}{4} 
\] 
expresses the circular period \(\pi\) as the value at \(s=1\) of the quadratic Hecke \(L\)-series associated with the Gaussian field \(\mathbb {Q}(i)\).

A remarkable analogue for the lemniscatic period, due to
Li, Long, and Tu \cite{LiLongTu}, is revisited in
Section~\ref{sec:gaussian-bridge}. Recall that the Dedekind eta function is
defined by
\[
\eta(\tau)
=
q^{1/24}
\prod_{n=1}^{\infty}(1-q^n),
\qquad
q=e^{2\pi i\tau}.
\]
They proved the identities~\cite[Theorem~1.1]{LiLongTu}
\[
2L\!\left(\eta(4\tau)^2\eta(8\tau)^2,1\right)^2
=
L\!\left(\eta(4\tau)^6,2\right),
\]
and
\[
L\!\left(\eta(4\tau)^6,2\right)
=
\frac14
K\!\left(\frac1{\sqrt2}\right)^2.
\]
Consequently,
\[
L\!\left(\eta(4\tau)^2\eta(8\tau)^2,1\right)
=
\frac{1}{2\sqrt2}
K\!\left(\frac1{\sqrt2}\right)
=
\frac{\varpi}{4}.
\]

The modular form
\[
\eta(4\tau)^2\eta(8\tau)^2
\]
is the weight-\(2\) newform associated with the elliptic curve
\[
E:\quad y^2=x^3-x,
\]
which has complex multiplication by \(\mathbb Z[i]\). The preceding
identity may therefore be viewed as a lemniscatic analogue of Gregory's
formula. In parallel with
\[
L(\chi_{-4},1)
=
\frac{\pi}{4},
\]
which expresses the circular period as a special \(L\)-value attached
to \(\mathbb Q(i)\), the formula
\[
L\!\left(\eta(4\tau)^2\eta(8\tau)^2,1\right)
=
\frac{\varpi}{4}
\]
expresses the lemniscatic period as a special value of the \(L\)-function
of a CM modular form attached to the same field.

Together with
\[
L\!\left(\eta(4\tau)^6,2\right)
=
\frac{\varpi^2}{8},
\]
one obtains the sequence
\[
L(\chi_{-4},1)
=
\frac{\pi}{4},
\qquad
L\!\left(\eta(4\tau)^2\eta(8\tau)^2,1\right)
=
\frac{\varpi}{4},
\qquad
L\!\left(\eta(4\tau)^6,2\right)
=
\frac{\varpi^2}{8}.
\]
The first identity recovers the circular period, the second the
lemniscatic period, and the third its square. This circle-versus-
lemniscate analogy, viewed through Hecke characters of the Gaussian
field, forms one of the conceptual themes of the present work.

\bigskip

The starting point of the paper is the identity
\begin{equation}
\label{eq:intro-main}
\left(
\int_0^{\pi/2}
\frac{dt}{\sqrt{2-\sin^2 t}}
\right)^2
=
\int_0^\infty
\frac{t\,dt}{\cosh t+\cos t},
\end{equation}
first observed by the first author.

Since
\[
\int_0^{\pi/2}
\frac{dt}{\sqrt{2-\sin^2 t}}
=
\frac1{\sqrt2}
K\!\left(\frac1{\sqrt2}\right),
\]
equation \eqref{eq:intro-main} may be rewritten as
\[
\int_0^\infty
\frac{t\,dt}{\cosh t+\cos t}
=
\frac12
K\!\left(\frac1{\sqrt2}\right)^2
=
\frac{\varpi^2}{8}.
\]

The integral on the left-hand side has appeared in several contexts in
analysis and mathematical physics; see
\cite{Kuznetsov,Chen,Ismail}
and the references therein. At first sight, however, there seems to be
no obvious reason why it should be governed by a singular elliptic
period.

The main goal of this paper is to explain that this phenomenon is not
isolated. We show that the same period
\[
K\!\left(\frac1{\sqrt2}\right)
\]
appears naturally in hyperbolic integral formulas, 
theta-function representations, discrete singular 
transforms, 
Eisenstein--Kronecker series, complex multiplication, 
and infinite products attached to the regular 
paperfolding sequence. These apparently unrelated 
occurrences are ultimately manifestations of a single 
modular quantity associated with the Gaussian elliptic 
curve.

Equation \eqref{eq:intro-main} is proved in
Theorem~\ref{Main1}. More generally, it is the first member of an
infinite family of Kuznetsov-type identities associated with singular
moduli, described in Theorem~\\ref{thm:singular-modulus-integrals}. The resulting framework
reveals a common structure linking elliptic periods, hyperbolic
integrals, theta functions, complex multiplication, and discrete
harmonic analysis.

\medskip

\noindent{\it Note}: Following the paper of Berndt 
\cite{Berndt-rama-j}, a large recent literature deals with
{\it Berndt--} or {\it Berndt--like integrals}, these are integrals
$$
\int_{0}^{\infty} \frac{x^{s-1}}{(\cosh(x) \pm \cos(x))^{p}} \, dx.
$$
We are not addressing this general case here: the interested 
reader can look, e.g., at \cite{GuXuZhou} and its bibliography.
One of the main results of our paper is stated in Theorem~\ref{thm:singular-modulus-integrals} below:

{\it For every positive integer \(n\),
\[
\begin{aligned}
\int_0^\infty
\frac{x\,dx}
     {\cos x+\cosh(\sqrt n\,x)}
+
\int_0^\infty
\frac{x\,dx}
     {\cosh x+\cos(\sqrt n\,x)}
=
K[\sqrt n]^2.
\end{aligned}
\]
}
which implies the result of Ismail, revisited by Berndt 
\cite[Theorem~1.1]{Berndt-rama-j}, by
taking $n=1$.

\section{Elliptic framework}

\subsection{Fourier multipliers and operator norms}

A basic instance in which the operator norm may be determined exactly
from the symbol occurs for Fourier multipliers. Let
\[
\mathcal Ff(\xi)=\widehat f(\xi)
\]
denote the Fourier transform on \(\mathbb R^n\). Given
\(m\in L^\infty(\mathbb R^n)\), define the multiplier operator
\[
T_mf=\mathcal F^{-1}(m\,\widehat f).
\]
Equivalently,
\[
\widehat{T_mf}(\xi)
=
m(\xi)\widehat f(\xi).
\]

By Plancherel's theorem,
\[
\begin{aligned}
\|T_mf\|_{L^2}^2
&=
\int_{\mathbb R^n}
|m(\xi)|^2
|\widehat f(\xi)|^2\,d\xi
\\
&\le
\|m\|_{L^\infty}^2
\|f\|_{L^2}^2.
\end{aligned}
\]
Taking functions whose Fourier transforms are concentrated near points
where \(|m|\) approaches its essential supremum yields the reverse
inequality. Hence
\[
\|T_m\|_{L^2\to L^2}
=
\|m\|_{L^\infty}.
\]

Thus, for translation-invariant operators, the \(L^2\)-norm is exactly
the supremum norm of the multiplier symbol.

For general pseudodifferential operators, the situation is more subtle.
Let \(a(x,\xi)\) be a smooth symbol and consider its 
Kohn--Nirenberg quantization \cite{KohnNirenberg1965}
\[
\operatorname{Op}(a)u(x)
=
(2\pi)^{-n}
\int_{\mathbb R^n}
e^{ix\cdot\xi}
a(x,\xi)\widehat u(\xi)\,d\xi.
\]
One does not generally have
\[
\|\operatorname{Op}(a)\|_{L^2\to L^2}
=
\|a\|_{L^\infty}.
\]
Instead, the norm depends on finitely many derivatives of the symbol.

A fundamental result in this direction is the
Calder\'on--Vaillancourt theorem
\cite{CalderonVaillancourt1971}, which asserts that
\[
\|\operatorname{Op}(a)\|_{L^2\to L^2}
\lesssim
\sum_{|\alpha|+|\beta|\le N}
\sup_{(x,\xi)}
\left|
\partial_x^\alpha
\partial_\xi^\beta
a(x,\xi)
\right|,
\]
for a sufficiently large integer \(N\) depending only on the dimension.
Thus the operator norm is controlled by finitely many symbol seminorms.

The norm problem considered by Calder\'on and Zygmund 
belongs to a different category. Their operators are 
discrete convolution operators, hence translation 
invariant. Therefore they admit an exact multiplier 
description analogous to the continuous Fourier 
multiplier theorem.

\subsection{Discrete singular transforms}
\label{subsec:discrete-singular-transforms}

Let
\[
K:\mathbb Z^2\setminus\{0\}\to\mathbb C
\]
satisfy
\[
|K(m)|
\le
\frac{C}{|m|^2}.
\]
Associated with \(K\) is the discrete convolution operator
\[
(Ta)(m)
=
\sum_{n\neq m}
a_nK(m-n),
\]
acting on
\[
a=(a_n)_{n\in\mathbb Z^2}.
\]

Its Fourier multiplier is the periodic function
\[
\chi(x)
=
\sum_{m\neq0}
K(m)e^{2\pi i(m,x)},
\qquad
x\in\mathbb T^2,
\]
where
\[
(m,x)=m_1x_1+m_2x_2.
\]

\begin{theorem}[Calder\'on--Zygmund]
\label{thm:calderon-zygmund}
Let \(T\) be the discrete singular transform associated with \(K\).
Then
\[
\|T\|_{\ell^2\to\ell^2}
=
\operatorname*{ess\,sup}_{x\in\mathbb T^2}
|\chi(x)|.
\]
\end{theorem}

\begin{proof}
The Fourier transform diagonalizes convolution operators. Writing
\[
\widehat a(x)
=
\sum_{m\in\mathbb Z^2}
a_m e^{-2\pi i(m,x)},
\]
one has
\[
\widehat{Ta}(x)
=
\chi(x)\widehat a(x).
\]
Parseval's identity yields
\[
\|Ta\|_2^2
=
\int_{\mathbb T^2}
|\chi(x)|^2
|\widehat a(x)|^2\,dx.
\]
Hence
\[
\|Ta\|_2
\le
\Bigl(
\operatorname*{ess\,sup}_{x\in\mathbb T^2}
|\chi(x)|
\Bigr)
\|a\|_2.
\]
The converse inequality follows by concentrating
\(\widehat a\) near points where \(|\chi|\) approaches its essential
supremum.
\end{proof}

Theorem~\ref{thm:calderon-zygmund} reduces the norm problem to the
study of a periodic function on the torus. The crucial observation of
Calder\'on and Zygmund is that, for the Gaussian kernel, this function
belongs naturally to the theory of elliptic functions.

\subsection{The Gaussian singular transform}
\label{subsec:gaussian-kernel}

Consider the kernel
\[
K(z)
=
\frac1{z^2},
\qquad
z=m+in,
\]
on the Gaussian lattice \(\mathbb Z[i]\).

Since
\[
|K(m,n)|
=
\frac1{m^2+n^2},
\]
the associated Fourier multiplier is
\begin{equation}
\phi(x,y)
=
\sum_{(m,n)\neq(0,0)}
\frac{e^{2\pi i(mx+ny)}}{(m+in)^2},
\qquad
(x,y)\in\mathbb T^2.
\label{eq:gaussian-multiplier}
\end{equation}

Consequently,
\begin{equation}
\|T\|_{\ell^2\to\ell^2}
=
\operatorname*{ess\,sup}_{(x,y)\in\mathbb T^2}
|\phi(x,y)|.
\label{eq:gaussian-norm}
\end{equation}

The problem is therefore reduced to determining the maximum of the
periodic function \(\phi\).

\subsection{The Eisenstein--Kronecker interpretation}
\label{subsec:kronecker-interpretation}

A remarkable observation due to Calder\'on and Zygmund 
is that the function
\[
\phi(x,y)
=
\sum_{(m,n)\neq(0,0)}
\frac{e^{2\pi i(mx+ny)}}{(m+in)^2}
\]
belongs naturally to the Eisenstein--Kronecker theory of elliptic
functions.

Let
\[
E_i
=
\mathbb C/\Lambda,
\qquad
\Lambda
=
\mathbb Z+i\mathbb Z,
\]
and let
\[
t=x+iy\in E_i.
\]
Associated with \(t\) is the lattice character
\[
\chi_t:\Lambda\longrightarrow\mathbb C^\times,
\qquad
\chi_t(m+in)
=
e^{2\pi i(mx+ny)}.
\]

The exponential factor occurring in the Fourier multiplier is therefore
precisely the character \(\chi_t\), and we may rewrite the series as
\[
\phi(t)
=
\sum_{\omega\in\Lambda\setminus\{0\}}
\frac{\chi_t(\omega)}{\omega^2}.
\]

Thus \(\phi(t)\) is essentially an Eisenstein--Kronecker series of
weight two associated with the Gaussian CM elliptic curve
\[
E_i
=
\mathbb C/(\mathbb Z+i\mathbb Z).
\]

Hence the norm problem becomes
\[
\|T\|_{\ell^2\to\ell^2}
=
\sup_{t\in E_i}
|\phi(t)|.
\]

In this form the problem no longer appears as a question about singular
integral operators, but as a question about the values of a special
elliptic function on the complex torus \(E_i\).

\subsection{Muckenhoupt's theorem}
\label{subsec:muckenhoupt-refinement}

Muckenhoupt computed the above supremum explicitly~\cite[Theorem~1]{Muck2}.
Using the symmetries of the multiplier together with 
a detailed analysis on a fundamental triangular region 
of the torus, he proved that the maximum is attained 
at the nontrivial real two-torsion point
\[
t=\frac12.
\]

The resulting value is
\begin{equation}
\|T\|_{\ell^2\to\ell^2}
=
-\phi\!\left(\frac12,0\right)
=
K\!\left(\frac1{\sqrt2}\right)^2,
\label{eq:muckenhoupt-value}
\end{equation}
where \(K\) denotes the complete elliptic integral of the first kind.

From the modern point of view, Muckenhoupt's theorem identifies the
operator norm of the discrete singular transform with a special
Eisenstein--Kronecker value on the Gaussian CM elliptic curve
\[
E_i
=
\mathbb C/(\mathbb Z+i\mathbb Z).
\]
More precisely, the maximizing point is the distinguished two-torsion
point
\[
t=\frac12\in E_i[2],
\]
and the norm is determined by the corresponding torsion-twisted lattice
sum
\[
\sum_{(m,n)\neq(0,0)}
\frac{(-1)^m}{(m+in)^2}.
\]

Thus a question originating in harmonic analysis is naturally
reinterpreted in the language of elliptic functions, torsion points,
and Eisenstein--Kronecker series. This observation provides the first
step toward the arithmetic interpretation developed in the following
sections.

\subsection{Arithmetic Significance and the Gaussian Elliptic Curve}
\label{subsec:examples-arithmetic-significance}

Theorem~\ref{thm:calderon-zygmund} reduces the computation of the norm of a
discrete singular transform to the problem of maximizing a periodic
function on a torus. In favorable situations, this periodic function is
a classical object from the theory of elliptic functions. In
particular, Calder\'on and Zygmund observed that the two-dimensional
Gaussian lattice example is closely related to Kronecker's theory of
elliptic functions and Eisenstein series
\cite{CalderonZygmund1954}.

\begin{example}[The classical discrete Hilbert transform]
\label{ex:discrete-hilbert-transform}

Consider the one-dimensional kernel
\begin{equation}
K(n)=\frac1n,
\qquad
n\in\mathbb Z\setminus\{0\}.
\label{eq:hilbert-kernel}
\end{equation}
The corresponding Fourier multiplier is
\begin{equation}
\chi(x)
=
\sum_{n\neq 0}
\frac{e^{2\pi i n x}}{n}.
\label{eq:hilbert-multiplier}
\end{equation}
In the principal-value sense,
\[
\chi(x)
=
2\pi i\Bigl(\frac12-x\Bigr),
\qquad
0<x<1,
\]
periodically extended to~$\mathbb T$. Hence
\[
|\chi(x)|\le \pi,
\]
with equality attained at the discontinuity points. Therefore~\cite{Schur1911},
\begin{equation}
\|H\|_{\ell^2\to\ell^2}
=
\sup_{x\in\mathbb T}|\chi(x)|
=
\pi.
\label{eq:discrete-hilbert-norm}
\end{equation}

\end{example}

\begin{example}[The Gaussian lattice]
\label{ex:gaussian-lattice}

Let
\begin{equation}
\Lambda=\mathbb Z+i\mathbb Z
\label{eq:gaussian-lattice}
\end{equation}
and consider the kernel
\begin{equation}
K(z)=\frac1{z^2},
\label{eq:gaussian-kernel-example}
\end{equation}
defined on
\(
\Lambda\setminus\{0\}.
\)
The corresponding Fourier multiplier is
\begin{equation}
\phi(x,y)
=
\sum_{(m,n)\neq(0,0)}
\frac{e^{2\pi i(mx+ny)}}{(m+in)^2}.
\label{eq:gaussian-multiplier-example}
\end{equation}
By Theorem~\ref{thm:calderon-zygmund},
\begin{equation}
\|T\|_{\ell^2\to\ell^2}
=
\sup_{(x,y)\in\mathbb T^2}
|\phi(x,y)|
=
-\phi\!\left(\frac12,0\right).
\label{eq:gaussian-supremum}
\end{equation}
A classical identity from the theory of elliptic functions yields
\begin{equation}
-\phi\!\left(\frac12,0\right)
=
K\!\left(\frac1{\sqrt2}\right)^2,
\label{eq:gaussian-elliptic-value}
\end{equation}
where
\[
K(k)
=
\int_0^{\pi/2}
\frac{d\theta}
{\sqrt{1-k^2\sin^2\theta}}
\]
denotes the complete elliptic integral of the first kind. Since
\[
K\!\left(\frac1{\sqrt2}\right)
=
\frac{\varpi}{\sqrt2},
\]
it follows that
\begin{equation}
\|T\|_{\ell^2\to\ell^2}
=
\frac{\varpi^2}{4}.
\label{eq:gaussian-norm-varpi}
\end{equation}

\end{example}

\subsection{Theta Functions and Fourier Multipliers}
\label{subsec:theta-functions}

The appearance of elliptic functions in the preceding example is not
accidental. Let
\[
E_\tau
=
\mathbb C/\Lambda_\tau,
\qquad
\Lambda_\tau
=
\mathbb Z+\tau\mathbb Z,
\qquad
\tau\in\mathbb H.
\]

For a point $ t=x+y\tau\in E_\tau$, consider the lattice character
\[
\chi_t(\omega)
=
\exp\!\left(
2\pi i\,
\frac{\Im(\overline{\omega}t)}
     {\Im(\tau)}
\right),
\qquad
\omega\in\Lambda_\tau.
\]
Kronecker considered twisted lattice sums of the form
\begin{equation}
\sum_{\omega\in\Lambda_\tau\setminus\{0\}}
\frac{\chi_t(\omega)}{\omega^k},
\label{eq:twisted-lattice-sum}
\end{equation}
which are among the prototypes of the modern
Eisenstein--Kronecker series.

A convenient way to organize these series is through the Kronecker
function. Let
\[
\theta_1(z,\tau)
=
2\sum_{r=0}^{\infty}
(-1)^r
q^{(r+1/2)^2}
\sin((2r+1)\pi z),
\qquad
q=e^{\pi i\tau},
\]
be the odd Jacobi theta function, and let
\[
\theta_1'(0,\tau)
=
\left.
\frac{\partial}{\partial z}
\theta_1(z,\tau)
\right|_{z=0}.
\]
The Kronecker function is defined by
\begin{equation}
F(z,w;\tau)
=
\frac{
\theta_1'(0,\tau)\,
\theta_1(z+w,\tau)
}{
\theta_1(z,\tau)\,
\theta_1(w,\tau)
}.
\label{eq:kronecker-function}
\end{equation}
Its Laurent expansion generates the Eisenstein--Kronecker series and
their variants; see Weil~\cite{Weil1976}.

Now we specialize to the Gaussian elliptic curve $E_i$. Writing $t=x+iy\in E_i$, the general character becomes
\[
\chi_t(m+in)
=
e^{2\pi i(mx+ny)}.
\]
Consequently, the Fourier multiplier appearing in
Example~\ref{ex:gaussian-lattice} may be written as
\begin{equation}
\phi(t)
=
\sum_{\omega\in(\mathbb Z+i\mathbb Z)\setminus\{0\}}
\frac{\chi_t(\omega)}{\omega^2}.
\label{eq:eisenstein-kronecker-gaussian}
\end{equation}
Equivalently,
\[
\phi(x,y)
=
\sum_{(m,n)\neq(0,0)}
\frac{e^{2\pi i(mx+ny)}}{(m+in)^2}.
\]

Thus \(\phi\) is naturally interpreted as a weight-two
Eisenstein--Kronecker series attached to the square lattice.
Consequently, the norm problem becomes
\begin{equation}
\|T\|_{\ell^2\to\ell^2}
=
\sup_{t\in E_i}
|\phi(t)|.
\label{eq:elliptic-norm-problem}
\end{equation}

This interpretation places the discrete singular integral naturally in
the framework of elliptic curves, theta functions, and
Eisenstein--Kronecker series. The operator norm is therefore governed by
special values of analytic objects attached to the Gaussian elliptic
curve
\[
E_i
=
\mathbb C/(\mathbb Z+i\mathbb Z),
\]
revealing a direct connection between discrete harmonic analysis and
the arithmetic of complex multiplication.

\subsection{Mumford's Eisenstein Series and the Gaussian CM Point}

We recall Mumford's Eisenstein series
\begin{equation}\label{eq:mumford-E2}
\mathcal E_2(\tau)
=
\sum_{m,n\in\mathbb Z}
\left[
\frac{1}{(2m\tau+2n+1)^2}
-
\frac{1}{((2m+1)\tau+2n)^2}
\right].
\end{equation}

Mumford proved the theta identity
\cite[p.~81]{Mumford}
\begin{equation}\label{eq:mumford-theta}
\theta_3(\tau)^4
=
\frac{4}{\pi^2}\mathcal E_2(\tau).
\end{equation}

The relevance of this series to Muckenhoupt's lattice sum is explained
by the identity
\[
-\varphi\!\left(\frac12,0\right)
=
\mathcal E_2(i).
\]

The appearance of the two quantities on either side reflects two
distinct pieces of arithmetic data associated with the Gaussian
elliptic curve
\[
E_i=\mathbb C/(\mathbb Z+i\mathbb Z).
\]

\begin{proposition}
\label{prop:two-inputs}

The identity
\[
-\varphi\!\left(\frac12,0\right)
=
\mathcal E_2(i)
\]
combines two independent arithmetic inputs.

The identity \[ -\varphi\!\left(\frac12,0\right) = \mathcal E_2(i) \] reflects the interaction of two distinct arithmetic structures. The CM point \(\tau=i\) determines the Gaussian elliptic curve \[ E_i=\mathbb C/(\mathbb Z+i\mathbb Z) \] and the corresponding Eisenstein value \(\mathcal E_2(i)\), while the two-torsion point \[ \frac12\in E_i[2] \] gives rise to the character \[ (m,n)\longmapsto(-1)^m, \] which twists the lattice sum defining \[ \varphi\!\left(\frac12,0\right). \] The resulting identity therefore relates a CM value of an Eisenstein series to a torsion-twisted Eisenstein--Kronecker sum on the same elliptic curve.
Consequently,
\(
-\varphi(1/2,0)
\)
may be viewed as a torsion-twisted Eisenstein--Kronecker value on the CM
elliptic curve \(E_i\).
\end{proposition}

\begin{proof}
The lattice
\[
\Lambda=\mathbb Z+i\mathbb Z
\]
determined by the CM point \(i\) gives rise to the elliptic curve
\[
E_i=\mathbb C/\Lambda.
\]
Evaluating Mumford's series
\eqref{eq:mumford-E2}
at \(\tau=i\) yields the CM value
\(\mathcal E_2(i)\).

On the other hand, the point
\(
1/2\in E_i[2]
\)
defines the character
\[
(m,n)\longmapsto
e^{2\pi i m/2}
=
(-1)^m.
\]
Substituting this character into
\eqref{eq:eisenstein-kronecker-gaussian}
gives
\[
\varphi\!\left(\frac12,0\right)
=
\sum_{(m,n)\ne(0,0)}
\frac{(-1)^m}{(m+in)^2}.
\]

Thus the left-hand side is determined by a torsion point, whereas the
right-hand side is determined by a CM point. The identity relates these
two natural arithmetic structures.
\end{proof}

\begin{theorem}
\label{thm:muckenhoupt-mumford}

At the Gaussian CM point \(\tau=i\),
\begin{equation}
\label{eq:central-arithmetic-identity}
-\varphi\!\left(\frac12,0\right)
=
K_0^2
=
\frac{\pi^2}{4}\theta_3(i)^4
=
\mathcal E_2(i).
\end{equation}

\end{theorem}

\begin{proof}
Muckenhoupt's identity gives
\[
-\varphi\!\left(\frac12,0\right)
=
K_0^2.
\]

Jacobi's classical formula yields
\[
K_0
=
K\!\left(\frac1{\sqrt2}\right)
=
\frac{\pi}{2}\theta_3(i)^2.
\]

Therefore
\[
K_0^2
=
\frac{\pi^2}{4}\theta_3(i)^4.
\]

Finally, evaluating
\eqref{eq:mumford-theta}
at \(\tau=i\) gives
\[
\frac{\pi^2}{4}\theta_3(i)^4
=
\mathcal E_2(i),
\]
which proves
\eqref{eq:central-arithmetic-identity}.
\end{proof}

\subsection{A General CM Pattern}

The Gaussian example fits naturally into the framework of complex
multiplication.

Let
\[
K=\mathbb Q(\sqrt D),
\qquad D<0,
\]
be an imaginary quadratic field, and let
\[
\tau_D\in\mathfrak H
\]
be a CM point. Put
\[
\Lambda_D
=
\mathbb Z+\tau_D\mathbb Z,
\qquad
E_{\tau_D}
=
\mathbb C/\Lambda_D.
\]

For a torsion point
\(
t\in E_{\tau_D}
\),
let
\[
\chi_t:\Lambda_D\to\mathbb C^\times
\]
denote the associated finite-order lattice character. One may then form
the Eisenstein--Kronecker value
\begin{equation}
\label{eq:EK-general}
\mathcal K_2(t,\tau_D)
=
\sum_{\omega\in\Lambda_D\setminus\{0\}}
\frac{\chi_t(\omega)}{\omega^2}.
\end{equation}

A fundamental theorem of the theory of complex multiplication asserts
that special values of Eisenstein--Kronecker series at torsion points
become algebraic after division by suitable powers of canonical CM
periods; see Weil \cite{Weil1976} and Damerell
\cite{Damerell1970,Damerell1971}.

The Gaussian case corresponds to
\[
D=-4,
\qquad
\tau_D=i,
\qquad
t=\frac12.
\]

The associated CM period is the lemniscatic period
\[
\Omega_{-4}
=
\varpi.
\]

By Theorem~\ref{thm:muckenhoupt-mumford},
\[
-\varphi\!\left(\frac12,0\right)
=
K_0^2
=
\frac{\varpi^2}{4}.
\]

Thus the extremal value occurring in Muckenhoupt's theorem is an
explicit CM period value attached to the Gaussian elliptic curve. Therefore the identity
\[
-\varphi\!\left(\frac12,0\right)
=
\mathcal E_2(i)
\]
provides a concrete link between discrete harmonic analysis,
theta functions, Eisenstein--Kronecker series, and the arithmetic of
complex multiplication.

\subsection{A Modular Interpretation via Eisenstein Series}
\label{subsec:modular-interpretation}

The identity of Muckenhoupt
\[
\|T\|
=
-\varphi\!\left(\frac12,0\right)
=
K\!\left(\frac1{\sqrt2}\right)^2
\]
admits a natural modular interpretation.

We recall Mumford's Eisenstein series 
(Equation \eqref{eq:mumford-E2} above)
\begin{equation*}
\mathcal E_2(\tau)
=
\sum_{m,n\in\mathbb Z}
\left[
\frac{1}{(2m\tau+2n+1)^2}
-
\frac{1}{((2m+1)\tau+2n)^2}
\right]
\end{equation*}
and Mumford's theta-function identity
(Equation \eqref{eq:mumford-theta} above)
\begin{equation*}
\theta_3(\tau)^4
=
\frac{4}{\pi^2}\,
\mathcal E_2(\tau).
\end{equation*}

On the other hand, the classical relation between 
theta functions and Eisenstein series states 


With \(q=e^{2\pi i\tau}\) and
\(\theta_3(\tau)=\sum_{n\in\mathbb Z}q^{n^2}\), one has
\begin{equation}
\label{eq:theta-E2}
\theta_3(\tau)^4
=
\frac{4E_2(4\tau)-E_2(\tau)}{3},
\end{equation}
where
\[
E_2(\tau)
=
1-24\sum_{n\ge1}\sigma_1(n)q^n
\]
is the normalized weight-two Eisenstein series.
In Zagier's normalization,
\(\mathcal{G}_2=-E_2/24\), the identity reads
\[
\theta_3(\tau)^4
=
8\bigl(\mathcal{G}_2(\tau)-4\mathcal{G}_2(4\tau)\bigr);
\]
see the calculation immediately preceding Proposition~11
in \cite[p.~27]{Zagier}.

\medskip

Combining \eqref{eq:mumford-theta} and \eqref{eq:theta-E2}
gives the following identity.

\begin{proposition}
\label{prop:mumford-eisenstein}
For every \(\tau\in\mathfrak H\),
\[
\mathcal E_2(\tau)
=
-\frac{\pi^2}{12}
\Bigl(E_2(\tau)-4E_2(4\tau)\Bigr).
\]
\end{proposition}

\begin{proof}
By Mumford's identity \eqref{eq:mumford-theta} and
the theta--Eisenstein identity \eqref{eq:theta-E2},
\[
\mathcal E_2(\tau)
=
\frac{\pi^2}{4}\theta_3(\tau)^4
=
-\frac{\pi^2}{12}
\Bigl(E_2(\tau)-4E_2(4\tau)\Bigr).
\]
\end{proof}

Now we specialize to the Gaussian CM point \(\tau=i\), for which
the elliptic curve
\[
E_i=\mathbb C/(\mathbb Z+i\mathbb Z)
\]
has complex multiplication by \(\mathbb Z[i]\).
At this point, Mumford's Eisenstein series gives the value of
Muckenhoupt's extremal lattice sum.

\begin{theorem}
\label{thm:mumford-gaussian}
At the Gaussian CM point \(\tau=i\),
\[
-\varphi\!\left(\frac12,0\right)
=
\mathcal E_2(i).
\]
Consequently,
\begin{equation}
\label{eq:CM-Eisenstein-formula}
-\varphi\!\left(\frac12,0\right)
=
-\frac{\pi^2}{12}
\Bigl(E_2(i)-4E_2(4i)\Bigr).
\end{equation}
\end{theorem}

\begin{proof}
The first identity is Theorem~\ref{thm:muckenhoupt-mumford}.
The second follows by applying
Proposition~\ref{prop:mumford-eisenstein} at \(\tau=i\).
\end{proof}

Equation~\eqref{eq:CM-Eisenstein-formula} gives a modular
interpretation of Muckenhoupt's constant. The quantity
\(-\varphi\!\left(\frac12,0\right)\) is at once an extremal
Eisenstein--Kronecker value, the square of the lemniscatic period,
and the value at \(\tau=i\) of Mumford's Eisenstein series. It is also
\(-\pi^2/12\) times the value at \(\tau=i\) of the weight-two
modular form
\[
E_2(\tau)-4E_2(4\tau).
\]

\subsection{Complex Multiplication, Torsion Points, and Hecke Characters}
\label{subsec:CM-Hecke}

The identity
\[
-\varphi\!\left(\frac12,0\right)
=
K\!\left(\frac1{\sqrt2}\right)^2
=
\mathcal E_2(i)
\]
admits a natural interpretation within the theory of complex
multiplication. Its arithmetic content arises from three ingredients:
a CM elliptic curve, a torsion point on that curve, and the class field
theory encoded by Hecke characters.

\medskip

Let $K=\mathbb Q(\sqrt D)$, with $D<0$,
be an imaginary quadratic field and let
$
\tau_D\in\mathfrak H
$
be a CM point. Put
\[
\Lambda_D
=
\mathbb Z+\tau_D\mathbb Z,
\qquad
E_D
=
\mathbb C/\Lambda_D.
\]

\medskip

For a torsion point
$
t\in E_D[N],
$
let
$
\chi_t:\Lambda_D\longrightarrow \mathbb C^\times
$
denote the associated finite-order lattice character,
\[
\chi_t(\omega)
=
e^{2\pi i\langle t,\omega\rangle}.
\]

Associated with the pair \((E_D,t)\) is the 
Eisenstein--Kronecker value 
(see Equation~\eqref{eq:EK-general} above)
\begin{equation*}
\mathcal K_2(t,\tau_D)
=
\sum_{\omega\in\Lambda_D\setminus\{0\}}
\frac{\chi_t(\omega)}{\omega^2}.
\end{equation*}

These quantities occupy a central place in the arithmetic theory of
elliptic curves with complex multiplication.

\begin{theorem}[Complex multiplication principle]
\label{thm:CM-Hecke}

Let \(\tau_D\) be a CM point and let
\(t\in E_D\) be a torsion point.

Then there exists a canonical CM period
\(\Omega_D\) such that
\[
\mathcal K_2(t,\tau_D)
=
\Omega_D^{\,2}\,
\alpha_D(t),
\]
where \(\alpha_D(t)\) is algebraic.

Furthermore, the algebraic factor depends on the 
torsion point and belongs to an abelian extension of 
\(K\) predicted by the theory of complex multiplication. 
As the torsion point varies, these algebraic quantities
generate the appropriate ring and ray class fields of 
\(K\), {\rm (see Weil \cite{Weil1976}, Damerell
\cite{Damerell1970,Damerell1971}, and
Silverman \cite[Chapter~II]{SilvermanAT}).}

\end{theorem}

\begin{proof}[Sketch of the proof]
This is a classical consequence of the theory of 
complex multiplication for elliptic curves. The lattice 
\(\Lambda_D\) determines a CM elliptic curve together 
with a distinguished period \(\Omega_D\). Theorems of
Weil \cite{Weil1976} and Damerell
\cite{Damerell1970,Damerell1971}
show that Eisenstein--Kronecker values at torsion points 
become algebraic after division by suitable powers of 
\(\Omega_D\). The resulting algebraic quantities lie 
in class fields determined by the torsion data. 
Also see \cite[Chapter~II]{SilvermanAT}.
\end{proof}

\begin{remark}
The preceding theorem cleanly separates the two 
arithmetic sources that appear in an 
Eisenstein--Kronecker value.
The CM point contributes the transcendental factor
\(\Omega_D\), while the torsion point contributes the 
algebraic factor \(\alpha_D(t)\). In modern language, 
the transcendental part is governed by periods and 
the algebraic part by Hecke characters and class field
theory.
\end{remark}

The Gaussian case is particularly simple. Here
\[
K=\mathbb Q(i), \qquad \tau=i, \qquad 
E_i = \mathbb C/(\mathbb Z+i\mathbb Z), \qquad
\text{and}
\qquad \operatorname{End}(E_i) \simeq \mathbb Z[i].
\]

The point $t=\dfrac12$ is a nontrivial \(2\)-torsion 
point. The associated character is
\[
\chi_t(m+ni) = e^{\pi i m} = (-1)^m.
\]

Consequently
\[
\mathcal K_2\!\left(\frac12,i\right)
=
\sum_{(m,n)\neq(0,0)} \frac{(-1)^m}{(m+ni)^2}
=
- \varphi\!\left(\frac12,0\right).
\]

Since \(\mathbb Q(i)\) has class number one, no 
nontrivial class-field extension is required in this 
situation. Combining
Theorem~\ref{thm:muckenhoupt-mumford} with the preceding 
identities gives the following corollary.

\begin{corollary}
\label{cor:gaussian-CM}

For the Gaussian CM elliptic curve one has
\[
\mathcal K_2\!\left(\frac12,i\right)
=
K\!\left(\frac1{\sqrt2}\right)^2
=
\mathcal E_2(i).
\]
Equivalently,
\[
-\varphi\!\left(\frac12,0\right)
=
K\!\left(\frac1{\sqrt2}\right)^2
=
\mathcal E_2(i).
\]

\end{corollary}

Thus Muckenhoupt's extremal value may be interpreted as a
torsion-twisted Eisenstein--Kronecker value on the Gaussian CM elliptic
curve. This places the norm problem naturally within the framework of
periods, class field theory, and complex multiplication.

\subsection{A Subordination Formula and a Theta-Function Interpretation}
\label{subsec:subordination-theta}

Now we use subordination to derive a theta-function representation
for the kernel 
\[
\frac{1}{\cosh t+\cos t}.
\]
The starting point is the subordination formula, which expresses
the Poisson semigroup as an integral of the heat semigroup.
On the circle, the heat kernel is a Jacobi theta function, and
this gives a second route from Muckenhoupt's identity to theta
functions.

\begin{definition}[Poisson semigroup]
The Poisson semigroup \((e^{-t\sqrt{-\Delta}})_{t>0}\)
on \(\mathbb R^d\) is defined by
\[
\widehat{e^{-t\sqrt{-\Delta}}f}(\xi)
=
e^{-t|\xi|}\widehat f(\xi),
\qquad \xi\in\mathbb R^d.
\]
\end{definition}

More generally, for \(0<\alpha<1\), the fractional Laplacian is
defined by
\[
\widehat{(-\Delta)^\alpha f}(\xi)
=
|\xi|^{2\alpha}\widehat f(\xi).
\]
Thus the case \(\alpha=\tfrac12\) gives the operator
\(\sqrt{-\Delta}\) and the semigroup \(e^{-t\sqrt{-\Delta}}\),
whose infinitesimal generator is \(-\sqrt{-\Delta}\).
On the circle \(\mathbb R/2\pi\mathbb Z\), the corresponding
multipliers are \(e^{-t|n|}\), \(n\in\mathbb Z\).

\begin{proposition}[Subordination formula for the Poisson semigroup]
\label{prop:poisson-subordination}
For \(t>0\) and \(\lambda\geq 0\),
\begin{equation}
\label{eq:bochner}
e^{-t\sqrt{\lambda}}
=
\int_0^\infty e^{-s\lambda}\eta_t(s)\,ds,
\qquad
\eta_t(s)
=
\frac{t}{2\sqrt{\pi}}\,
s^{-3/2}e^{-t^2/(4s)}.
\end{equation}
In particular, for \(n\in\mathbb Z\),
\[
e^{-t|n|}
=
\int_0^\infty e^{-sn^2}\eta_t(s)\,ds.
\]
On \(\mathbb R\), the same subordination formula gives
\[
P_t(x)
=
\int_0^\infty G_s(x)\eta_t(s)\,ds,
\]
where
\[
P_t(x)=\frac{1}{\pi}\frac{t}{x^2+t^2},
\qquad
G_s(x)=\frac{1}{\sqrt{4\pi s}}e^{-x^2/(4s)}
\]
are the Poisson and heat kernels, respectively.
\end{proposition}

\begin{proof}
The scalar identity follows from the classical Gaussian integral
\[
\int_0^\infty e^{-u^2-b^2/u^2}\,du
=
\frac{\sqrt{\pi}}{2}e^{-2b},
\qquad b\geq 0,
\]
by putting \(u=t/(2\sqrt{s})\) and
\(b=t\sqrt{\lambda}/2\). Taking \(\lambda=n^2\) gives the
formula for the circular Fourier modes.

For the real-line kernel, direct integration gives
\[
\int_0^\infty G_s(x)\eta_t(s)\,ds
=
\frac{t}{4\pi}
\int_0^\infty
s^{-2}e^{-(x^2+t^2)/(4s)}\,ds
=
\frac{t}{\pi(x^2+t^2)}.
\]
\end{proof}

\begin{theorem}[An integral representation of
  \texorpdfstring{\((\cosh t+\cos t)^{-1}\)}{the kernel}]
\label{thm:theta-subordination}
For \(t>0\),
\begin{equation}
\label{eq:cosh-cos-integral}
\frac{1}{\cosh t+\cos t}
=
\frac{t}{2\sqrt{\pi}\,\sinh t}
\int_0^\infty
s^{-3/2}e^{-t^2/(4s)}
\theta_4\!\left(\frac{t}{2},e^{-s}\right)\,ds,
\end{equation}
where
\[
\theta_4(z,q)
=
\sum_{n\in\mathbb Z}(-1)^n q^{n^2}e^{2inz},
\qquad |q|<1.
\]
Equivalently,
\begin{equation}
\label{eq:cosh-cos-theta3}
\frac{1}{\cosh t+\cos t}
=
\frac{t}{2\sqrt{\pi}\,\sinh t}
\int_0^\infty
s^{-3/2}e^{-t^2/(4s)}
\theta_3\!\left(\frac{t+\pi}{2},e^{-s}\right)\,ds.
\end{equation}
\end{theorem}

\begin{proof}
The Fourier expansion of the circular Poisson kernel is
\[
\frac{\sinh a}{\cosh a-\cos x}
=
\sum_{n\in\mathbb Z}e^{-a|n|}e^{inx},
\qquad a>0.
\]
Replacing \(x\) by \(x+\pi\) and then setting \(a=x=t\)
gives
\begin{equation}
\label{eq:specialized}
\frac{\sinh t}{\cosh t+\cos t}
=
\sum_{n\in\mathbb Z}(-1)^n e^{-t|n|}e^{int}.
\end{equation}
By Proposition~\ref{prop:poisson-subordination},
\[
\sum_{n\in\mathbb Z}
\int_0^\infty e^{-sn^2}\eta_t(s)\,ds
=
\sum_{n\in\mathbb Z}e^{-t|n|}
<\infty.
\]
Thus the sum and integral may be interchanged, yielding
\[
\frac{\sinh t}{\cosh t+\cos t}
=
\int_0^\infty \eta_t(s)
\sum_{n\in\mathbb Z}(-1)^n e^{-sn^2}e^{int}\,ds
=
\int_0^\infty \eta_t(s)
\theta_4\!\left(\frac{t}{2},e^{-s}\right)\,ds.
\]
Dividing by \(\sinh t\) gives \eqref{eq:cosh-cos-integral}.
Finally, \eqref{eq:cosh-cos-theta3} follows from
\[
\theta_4(z,q)=\theta_3\!\left(z+\frac{\pi}{2},q\right).
\]
\end{proof}

The role of Poisson summation is to pass between the Fourier and
Gaussian representations of the circular heat kernel. Explicitly,
with respect to Lebesgue measure on a circle of length \(2\pi\),
\[
\frac{1}{2\pi}\,
\theta_3\!\left(\frac{x}{2},e^{-s}\right)
=
\frac{1}{\sqrt{4\pi s}}
\sum_{k\in\mathbb Z}
e^{-(x-2\pi k)^2/(4s)}.
\]
In particular, the theta factor in
\eqref{eq:cosh-cos-theta3} is \(2\pi\) times the circular heat
kernel evaluated at \(x=t+\pi\). The theorem therefore expresses
the shifted circular Poisson kernel as a weighted integral of
circular heat kernels.

Muckenhoupt's identity gives
\begin{equation}
\label{eq:main-structural}
\left(
\int_0^{\pi/2}\frac{du}{\sqrt{2-\sin^2 u}}
\right)^2
=
\int_0^\infty\frac{t}{\cosh t+\cos t}\,dt.
\end{equation}
Substituting \eqref{eq:cosh-cos-theta3} into the right-hand side
makes the theta representation of this identity explicit:
\[
\left(
\int_0^{\pi/2}\frac{du}{\sqrt{2-\sin^2 u}}
\right)^2
=
\int_0^\infty \frac{t}{\sinh t}
\left[
\int_0^\infty
\eta_t(s)\,
\theta_3\!\left(\frac{t+\pi}{2},e^{-s}\right)\,ds
\right]dt.
\]
Thus Muckenhoupt's identity identifies the square of the
lemniscatic period with a weighted integral of the shifted
circular Poisson kernel. Subordination then expresses the same
quantity in terms of the circular heat kernel, complementing
the description through complex multiplication and
Eisenstein--Kronecker series.

\section{Kuznetsov-Type Integral Representations and Theta Functions}
\label{sec:Kuznetsov}

The purpose of this section is to place the hyperbolic integral
considered in this paper within a broader family parametrized by an
elliptic modulus. The starting point is an integral representation due
to Kuznetsov, extending an identity arising in the work of Berndt, Ismail and
Valent. Differentiation with respect to the spectral parameter produces
a family of moment identities. At singular moduli, these identities
yield explicit evaluations of hyperbolic integrals in terms of special
values of complete elliptic integrals.

Throughout this section, let ~\cite{Lawden,WW}
\[
0<k<1,
\qquad
k'=\sqrt{1-k^2},
\]
and write, as usual
\[
K=K(k),
\qquad
K'=K(k').
\]
Thus
\[
K(k)
=
\int_0^{\pi/2}
\frac{d\theta}
     {\sqrt{1-k^2\sin^2\theta}}
=
\int_0^1
\frac{dt}
     {\sqrt{(1-t^2)(1-k^2t^2)}}.
\]

The associated period ratio and elliptic {\it nome} are
\[
\tau
=
i\frac{K'}{K},
\qquad
q
=
e^{\pi i\tau}
=
e^{-\pi K'/K}.
\]

\subsection{Kuznetsov's Integral Representation}
\label{subsec:Kuznetsov-integral}

The following result is fundamental for our purposes.

\begin{theorem}[Kuznetsov \cite{Kuznetsov}]
\label{thm:Kuznetsov}

Let \(u\in\mathbb C\) satisfy
\[
|\Re(u)| < K \qquad |\Im(u)| < K'.
\]
Then
\begin{equation}
\label{eq:Kuznetsov-original}
\frac12
\int_{-\infty}^{\infty}
\frac{\sin(u\sqrt{x})}{\sqrt{x}}\,
\frac{dx}
     {\cos(K\sqrt{x})+\cosh(K'\sqrt{x})}
=
\frac{\operatorname{sn}(u,k)}
     {\operatorname{cd}(u,k)}.
\end{equation}

\medskip

\noindent
Note: {\rm On the positive real axis, \(\sqrt{x}\) 
denotes the positive square root, while on the negative 
real axis we use $\sqrt{x}=i\sqrt{|x|}$.

Also, if $u = \displaystyle\int_0^y 
(1 - t^2)^{-1/2} (1 - k^2 t^2)^{-1/2} \, dt$, 
then sn and dn are defined by
$\operatorname{sn}(u, k) := y$ and
$\operatorname{dn}(u,k):=
\sqrt{1-k^2\operatorname{sn}^2(u,k)}$; furthermore
$\operatorname{cd}(u,k) :=
\dfrac{\operatorname{cn}(u,k)}
     {\operatorname{dn}(u,k)}$
(see, e.g.,  \cite[Ch.~11]{Hancock} or \cite[Ch.~2]{Lawden} 
for more details).}
\end{theorem}

Kuznetsov proves this identity by passing from the \(x\)-plane to the
square-root variable and applying the residue theorem to an appropriate
meromorphic integrand. The relevant poles are simple, and the resulting
residue expansion can be identified with a Fourier expansion of the
corresponding Jacobi elliptic function.

\medskip

Since
\[
\operatorname{cd}(u,k)
=
\frac{\operatorname{cn}(u,k)}
     {\operatorname{dn}(u,k)},
\]
the right-hand side of \eqref{eq:Kuznetsov-original} may equivalently be
written as
\[
\frac{\operatorname{sn}(u,k)}
     {\operatorname{cd}(u,k)}
=
\frac{
\operatorname{sn}(u,k)\operatorname{dn}(u,k)
}{
\operatorname{cn}(u,k)
}.
\]

\subsection{Decomposition into Two Hyperbolic Integrals}
\label{subsec:Kuznetsov-decomposition}

For later use, it is convenient to split the integral in
Theorem~\ref{thm:Kuznetsov} at the origin.

On the positive half-axis, make the substitution
\[
x=t^2,
\qquad
t>0.
\]
Then
\[
\sqrt{x}=t,
\qquad
dx=2t\,dt,
\]
and therefore
\begin{equation}
\label{eq:Kuznetsov-positive-part}
\frac12
\int_0^\infty
\frac{\sin(u\sqrt{x})}{\sqrt{x}}\,
\frac{dx}
     {\cos(K\sqrt{x})+\cosh(K'\sqrt{x})}
=
\int_0^\infty
\frac{\sin(ut)}
     {\cos(Kt)+\cosh(K't)}\,dt.
\end{equation}

On the negative half-axis, write
\[
x=-t^2,
\qquad
t>0.
\]
As \(x\) increases from \(-\infty\) to \(0\), the variable \(t\)
decreases from \(+\infty\) to \(0\), and
\[
dx=-2t\,dt,
\qquad
\sqrt{x}=it.
\]
Moreover,
\[
\frac{\sin(u\sqrt{x})}{\sqrt{x}}
=
\frac{\sin(iut)}{it}
=
\frac{\sinh(ut)}{t},
\]
while
\[
\cos(K\sqrt{x})
=
\cosh(Kt),
\qquad
\cosh(K'\sqrt{x})
=
\cos(K't).
\]
It follows that
\begin{equation}
\label{eq:Kuznetsov-negative-part}
\frac12
\int_{-\infty}^0
\frac{\sin(u\sqrt{x})}{\sqrt{x}}\,
\frac{dx}
     {\cos(K\sqrt{x})+\cosh(K'\sqrt{x})}
=
\int_0^\infty
\frac{\sinh(ut)}
     {\cosh(Kt)+\cos(K't)}\,dt.
\end{equation}

Combining \eqref{eq:Kuznetsov-positive-part} and
\eqref{eq:Kuznetsov-negative-part}, we obtain the following equivalent
form of Kuznetsov's identity:
\begin{equation}
\label{eq:Kuznetsov-split}
\begin{aligned}
&\int_0^\infty
\frac{\sin(ut)}
     {\cos(Kt)+\cosh(K't)}\,dt
\\
&\qquad
+
\int_0^\infty
\frac{\sinh(ut)}
     {\cosh(Kt)+\cos(K't)}\,dt
=
\frac{\operatorname{sn}(u,k)}
     {\operatorname{cd}(u,k)}.
\end{aligned}
\end{equation}

This decomposition exhibits the complementary roles of the two elliptic
periods \(K\) and \(K'\): the first denominator involves oscillation at
the scale \(K\) and exponential decay at the scale \(K'\), whereas in
the second denominator their roles are interchanged.

\subsection{Differentiation under the Integral Sign}
\label{subsec:Kuznetsov-differentiation}

We next justify differentiation of
\eqref{eq:Kuznetsov-split} with respect to the spectral parameter \(u\).

\begin{lemma}
\label{lem:differentiation-Kuznetsov}

The functions
\[
F_1(u)
=
\int_0^\infty
\frac{\sin(ut)}
     {\cos(Kt)+\cosh(K't)}\,dt
\]
and
\[
F_2(u)
=
\int_0^\infty
\frac{\sinh(ut)}
     {\cosh(Kt)+\cos(K't)}\,dt
\]
are holomorphic in the strip
\[
|\Re(u)| < K, \qquad |\Im(u)| < K'.
\]
Moreover, both integrals may be differentiated with respect to \(u\)
under the integral sign, locally uniformly in this strip.
\end{lemma}

\begin{proof}

Let \(C\) be a compact subset of the strip
\[
\mathcal S
=
\left\{
u\in\mathbb C:
|\Re(u)| < K, \ |\Im(u)| < K'
\right\}.
\]
There exists \(\delta>0\) such that
\[
|\Re(u) \leq K - \delta,
\qquad
|\Im(u)|
\le K'-\delta
\]
for every \(u\in C\).

\medskip

First consider the integrand
\[
f_1(u,t)
=
\frac{\sin(ut)}
     {\cos(Kt)+\cosh(K't)}.
\]
For \(t>0\),
\[
\cos(Kt)+\cosh(K't)
\ge
\cosh(K't)-1.
\]
Since
\[
\cosh(K't)-1
\asymp e^{K't}
\qquad
(t\to\infty),
\]
there exist \(t_0>0\) and \(c_1>0\) such that
\[
\cos(Kt)+\cosh(K't)
\ge
c_1e^{K't}
\]
for \(t\ge t_0\).

Furthermore,
\[
|\sin(ut)|
\le
e^{|\Im(u)|t}
\le
e^{(K'-\delta)t}
\]
for \(u\in C\). Consequently, for \(t\ge t_0\),
\[
|f_1(u,t)|
\le
C_1e^{-\delta t},
\]
where \(C_1\) is independent of \(u\in C\).

More generally, for every integer \(r\ge0\),
the \(r\)-th derivative of \(\sin(ut)\) with respect to \(u\) is of the
form
\[
t^r\sin\!\left(ut+\frac{r\pi}{2}\right).
\]
It follows that
\[
\left|
\frac{\partial^r f_1}{\partial u^r}(u,t)
\right|
\le
C_{1,r}t^re^{-\delta t},
\qquad
u\in C,\quad t\ge t_0.
\]
In particular,
\[
\frac{\partial f_1}{\partial u}(u,t)
=
\frac{t\cos(ut)}
     {\cos(Kt)+\cosh(K't)}
\]
is dominated by an integrable function independent of \(u\in C\).

Now we consider
\[
f_2(u,t)
=
\frac{\sinh(ut)}
     {\cosh(Kt)+\cos(K't)}.
\]
For \(t>0\),
\[
\cosh(Kt)+\cos(K't)
\ge
\cosh(Kt)-1.
\]
Since
\[
\cosh(Kt)-1
\asymp e^{Kt}
\qquad
(t\to\infty),
\]
there exist \(t_1>0\) and \(c_2>0\) such that
\[
\cosh(Kt)+\cos(K't)
\ge
c_2e^{Kt}
\]
for \(t\ge t_1\).

For \(u\in C\),
\[
|\sinh(ut)|
\le
e^{|\Re(u)|t}
\le
e^{(K-\delta)t}.
\]
Hence
\[
|f_2(u,t)|
\le
C_2e^{-\delta t},
\qquad
u\in C,\quad t\ge t_1.
\]

Similarly, for every integer \(r\ge0\),
\[
\left|
\frac{\partial^r f_2}{\partial u^r}(u,t)
\right|
\le
C_{2,r}t^re^{-\delta t},
\qquad
u\in C,\quad t\ge t_1.
\]
In particular,
\[
\frac{\partial f_2}{\partial u}(u,t)
=
\frac{t\cosh(ut)}
     {\cosh(Kt)+\cos(K't)}
\]
is dominated at infinity by an integrable function independent of
\(u\in C\).

It remains to examine the behavior near \(t=0\). Uniformly for \(u\in C\),
\[
\sin(ut)=ut+O(t^3),
\qquad
\sinh(ut)=ut+O(t^3),
\]
and
\[
\cos(Kt)+\cosh(K't)
=
2+O(t^2),
\]
as well as
\[
\cosh(Kt)+\cos(K't)
=
2+O(t^2).
\]
Thus
\[
f_1(u,t)=O(t),
\qquad
f_2(u,t)=O(t)
\]
locally uniformly for \(u\in C\).

Likewise,
\[
\frac{\partial f_1}{\partial u}(u,t)
=
\frac{t}{2}+O(t^3),
\qquad
\frac{\partial f_2}{\partial u}(u,t)
=
\frac{t}{2}+O(t^3),
\]
uniformly for \(u\in C\). Hence the integrands and their \(u\)-derivatives
are locally integrable at the origin.

Since \(e^{-\delta t}\) and \(t^re^{-\delta t}\) are integrable on
\((1,\infty)\) for every \(r\ge0\), differentiation under the integral
sign follows by dominated convergence, locally uniformly in \(u\).
The same estimates, together with the holomorphic dependence of the
integrands on \(u\), prove that \(F_1\) and \(F_2\) are holomorphic on
\(\mathcal S\).
\end{proof}

As a consequence, differentiating
\eqref{eq:Kuznetsov-split} with respect to \(u\) gives
\begin{equation}
\label{eq:Kuznetsov-first-derivative}
\begin{aligned}
&\int_0^\infty
\frac{t\cos(ut)}
     {\cos(Kt)+\cosh(K't)}\,dt
\\
&\qquad
+
\int_0^\infty
\frac{t\cosh(ut)}
     {\cosh(Kt)+\cos(K't)}\,dt
=
\frac{d}{du}
\left(
\frac{\operatorname{sn}(u,k)}
     {\operatorname{cd}(u,k)}
\right).
\end{aligned}
\end{equation}

Since
\[
\frac{\operatorname{sn}(u,k)}
     {\operatorname{cd}(u,k)}
=
\frac{
\operatorname{sn}(u,k)\operatorname{dn}(u,k)
}{
\operatorname{cn}(u,k)
},
\]
and
\[
\operatorname{sn}(0,k)=0,
\qquad
\operatorname{cn}(0,k)=1,
\qquad
\operatorname{dn}(0,k)=1,
\qquad
\frac{\partial}{\partial u}\operatorname{sn}(0,k)=1,
\]
one has
\[
\left.
\frac{d}{du}
\left(
\frac{\operatorname{sn}(u,k)}
     {\operatorname{cd}(u,k)}
\right)
\right|_{u=0}
=
1.
\]

Evaluating \eqref{eq:Kuznetsov-first-derivative} at \(u=0\) therefore
yields the fundamental identity
\begin{equation}
\label{eq:Kuznetsov-first-moment}
\int_0^\infty
\frac{t}
     {\cos(Kt)+\cosh(K't)}\,dt
+
\int_0^\infty
\frac{t}
     {\cosh(Kt)+\cos(K't)}\,dt
=
1.
\end{equation}

\subsection{The First Moment Identity}
\label{subsec:first-moment}

Differentiating \eqref{eq:Kuznetsov-split} at \(u=0\) and using
Lemma~\ref{lem:differentiation-Kuznetsov} gives
\[
\int_0^\infty
\frac{t\,dt}
     {\cos(Kt)+\cosh(K't)}
+
\int_0^\infty
\frac{t\,dt}
     {\cosh(Kt)+\cos(K't)}
=
\left.
\frac{d}{du}
\left(
\frac{\operatorname{sn}(u,k)}
     {\operatorname{cd}(u,k)}
\right)
\right|_{u=0}.
\]

The local expansions
\cite[p.~37]{Lawden}
\[
\operatorname{sn}(u,k)
=
u+O(u^3),
\qquad
\operatorname{cn}(u,k)
=
1+O(u^2),
\qquad
\operatorname{dn}(u,k)
=
1+O(u^2),
\]
imply that
\[
\frac{\operatorname{sn}(u,k)}
     {\operatorname{cd}(u,k)}
=
u+O(u^3).
\]
Hence
\[
\left.
\frac{d}{du}
\left(
\frac{\operatorname{sn}(u,k)}
     {\operatorname{cd}(u,k)}
\right)
\right|_{u=0}
=
1.
\]

We therefore obtain the following identity.

\begin{theorem}\label{Main1}
\label{thm:Kuznetsov-first-moment}

For every \(0<k<1\),
\begin{equation}
\label{eq:first-moment}
\int_0^\infty
\frac{t\,dt}
     {\cos(Kt)+\cosh(K't)}
+
\int_0^\infty
\frac{t\,dt}
     {\cosh(Kt)+\cos(K't)}
=
1.
\end{equation}

Equivalently, after the change of variables \(x=Kt\),

\begin{equation}
\label{eq:Kuznetsov-normalized-family}
\begin{aligned}
&\int_0^\infty
\frac{x\,dx}
     {\cos x+\cosh\!\left(\frac{K'}Kx\right)}
\\
&\qquad
+
\int_0^\infty
\frac{x\,dx}
     {\cosh x+\cos\!\left(\frac{K'}Kx\right)}
=
K(k)^2.
\end{aligned}
\end{equation}

\end{theorem}

It is important to note that
Theorem~\ref{thm:Kuznetsov-first-moment}
evaluates the \emph{sum} of two hyperbolic integrals. In general, the
individual summands are different.

For later reference, we set
\[
A(k)
=
\int_0^\infty
\frac{x\,dx}
     {\cos x+\cosh\!\left(\frac{K'}Kx\right)},
\]
and
\[
B(k)
=
\int_0^\infty
\frac{x\,dx}
     {\cosh x+\cos\!\left(\frac{K'}Kx\right)}.
\]

Then
\[
A(k)+B(k)=K(k)^2.
\]

Under the complementary-modulus transformation
\[
k\longmapsto k',
\]
the roles of \(K\) and \(K'\) are interchanged. Thus the two integrals
naturally correspond to the two complementary elliptic periods.

\subsection{Higher Moments}
\label{subsec:higher-moments}

Kuznetsov's formula contains considerably more information than the
first derivative at the origin. Expanding both sides of
\eqref{eq:Kuznetsov-original} in powers of \(u\) yields a complete
sequence of moment identities.

\begin{corollary}[Kuznetsov]
\label{cor:Kuznetsov-moments}

For every integer \(m\ge0\),
\[
\frac12
\int_{-\infty}^{\infty}
\frac{x^m\,dx}
     {\cos(K\sqrt{x})+\cosh(K'\sqrt{x})}
=
(-1)^m
\left.
\frac{d^{\,2m+1}}{du^{2m+1}}
\left(
\frac{\operatorname{sn}(u,k)}
     {\operatorname{cd}(u,k)}
\right)
\right|_{u=0}.
\]

\end{corollary}

\begin{proof}

The Taylor expansion
\[
\frac{\sin(u\sqrt{x})}{\sqrt{x}}
=
\sum_{m=0}^{\infty}
\frac{(-1)^m}{(2m+1)!}
u^{2m+1}x^m
\]
may be integrated termwise in a sufficiently small neighborhood of the
origin. The justification is identical to that in
Lemma~\ref{lem:differentiation-Kuznetsov}; all higher derivatives are
dominated by a polynomial in \(t\) multiplied by an exponentially
decreasing function.

Comparing coefficients of \(u^{2m+1}\) on both sides of
\eqref{eq:Kuznetsov-original} yields the result.

\end{proof}

For example, the expansions
\cite[p.~37]{Lawden}
\[
\operatorname{sn}(u,k)
=
u-\frac{1+k^2}{6}u^3+O(u^5),
\]
\[
\operatorname{cn}(u,k)
=
1-\frac12u^2+O(u^4),
\]
and
\[
\operatorname{dn}(u,k)
=
1-\frac{k^2}{2}u^2+O(u^4)
\]
give
\[
\frac{\operatorname{sn}(u,k)}
     {\operatorname{cd}(u,k)}
=
u+\frac{1-2k^2}{3}u^3+O(u^5).
\]

Consequently,
\[
\frac12
\int_{-\infty}^{\infty}
\frac{x\,dx}
     {\cos(K\sqrt{x})+\cosh(K'\sqrt{x})}
=
2(2k^2-1).
\]

Higher moments are polynomial expressions in \(k^2\), obtained from the
Taylor coefficients of the function
\[
\frac{\operatorname{sn}(u,k)}
     {\operatorname{cd}(u,k)}.
\]

\subsection{Theta-Function Formulation}
\label{subsec:theta-formulation}

Now we express Kuznetsov's function in terms of Jacobi theta functions.

For \(z\in\mathbb C\) and \(\Im\tau>0\), recall the Fourier
expansions of the Jacobi theta functions \cite[p.~5]{Lawden}:
\[
\begin{aligned}
\theta_1(z;\tau)
&=
2\sum_{n=0}^{\infty}
(-1)^n
q^{(n+\frac12)^2}
\sin((2n+1)z),
\\
\theta_2(z;\tau)
&=
2\sum_{n=0}^{\infty}
q^{(n+\frac12)^2}
\cos((2n+1)z),
\\
\theta_3(z;\tau)
&=
1+
2\sum_{n=1}^{\infty}
q^{n^2}\cos(2nz),
\\
\theta_4(z;\tau)
&=
1+
2\sum_{n=1}^{\infty}
(-1)^nq^{n^2}\cos(2nz),
\end{aligned}
\]
where
\[
q=e^{\pi i\tau}.
\]

We use the standard notation
\[
\theta_j(\tau)
=
\theta_j(0;\tau),
\qquad
j=2,3,4,
\]
and note that
\[
\theta_1(0;\tau)=0.
\]

Let
\[
v=\frac{\pi u}{2K},
\qquad
\tau=i\frac{K'}K.
\]

The Jacobi elliptic functions admit the classical theta-function
representations
\cite[p.~24]{Lawden}
\[
\operatorname{sn}(u,k)
=
\frac{\theta_3(\tau)\theta_1(v;\tau)}
     {\theta_2(\tau)\theta_4(v;\tau)},
\]
\[
\operatorname{cn}(u,k)
=
\frac{\theta_4(\tau)\theta_2(v;\tau)}
     {\theta_2(\tau)\theta_4(v;\tau)},
\]
and
\[
\operatorname{dn}(u,k)
=
\frac{\theta_4(\tau)\theta_3(v;\tau)}
     {\theta_3(\tau)\theta_4(v;\tau)}.
\]

Substituting these formulas into
\(
\operatorname{sn}(u,k)/\operatorname{cd}(u,k)
\)
gives

\begin{equation}
\label{eq:Kuznetsov-theta-quotient}
\frac{\operatorname{sn}(u,k)}
     {\operatorname{cd}(u,k)}
=
\frac{\theta_1(v;\tau)\theta_3(v;\tau)}
     {\theta_2(v;\tau)\theta_4(v;\tau)}.
\end{equation}

Combining
\eqref{eq:Kuznetsov-original}
with
\eqref{eq:Kuznetsov-theta-quotient}
yields the theta-function representation

\[
\frac12
\int_{-\infty}^{\infty}
\frac{\sin(u\sqrt{x})}{\sqrt{x}}\,
\frac{dx}
     {\cos(K\sqrt{x})+\cosh(K'\sqrt{x})}
=
\frac{\theta_1(v;\tau)\theta_3(v;\tau)}
     {\theta_2(v;\tau)\theta_4(v;\tau)}.
\]

Thus Kuznetsov's kernel is represented by a quotient of Jacobi theta
functions.
What makes this identity especially striking is that the theta constants cancel, leaving a quotient in which each of the four Jacobi theta functions appears exactly once.

\subsection{Singular Moduli}
\label{subsec:singular-moduli}

The quotient
\[
\frac{K'(k)}{K(k)}
\]
is strictly decreasing as a function of $k\in (0,1)$, and satisfies~\cite{Lawden,Borwein}
\[
\lim_{k\to0^+}\frac{K'(k)}{K(k)}
=
+\infty,
\qquad
\lim_{k\to1^-}\frac{K'(k)}{K(k)}
=
0.
\]
Hence, for every positive real number \(\lambda\), there exists a unique
modulus \(k(\lambda)\in(0,1)\) such that
\[
\frac{K'(k(\lambda))}
     {K(k(\lambda))}
=
\lambda.
\]
In particular, for every positive integer \(n\) there exists a unique
modulus \(k(n)\) satisfying
\[
\frac{K'(k(n))}
     {K(k(n))}
=
\sqrt n.
\]
The number \(k(n)\) is called the \emph{singular modulus of order \(n\)}~\cite{Borwein}.
We write
\[
K[\sqrt n]
=
K(k(n)).
\]

In the case needed here, the Gauss hypergeometric function is given by
\[
{}_2F_1\!\left(\frac12,\frac12;1;z\right)
=
\sum_{m=0}^{\infty}
\left(\frac{(\tfrac12)_m}{m!}\right)^2 z^m,
\qquad |z|<1,
\]
where \((a)_0=1\) and \((a)_m=a(a+1)\cdots(a+m-1)\) for \(m\geq 1\).

The complete elliptic integral of the first kind satisfies
\[
K(k)
=
\frac{\pi}{2}\,
{}_2F_1\!\left(\frac12,\frac12;1;k^2\right),
\qquad 0<k<1.
\]
Applying this formula to \(k(n)\) and its complementary modulus
\(\sqrt{1-k(n)^2}\), we obtain the hypergeometric form of the
defining equation for \(k(n)\):
\[
\sqrt n
=
\frac{
{}_2F_1\!\left(\frac12,\frac12;1;1-k(n)^2\right)
}{
{}_2F_1\!\left(\frac12,\frac12;1;k(n)^2\right)
}.
\]
At a singular modulus one has
\[
\tau
=
i\frac{K'}K
=
i\sqrt n,
\]
which is an imaginary quadratic point. 
Therefore the corresponding elliptic curve
The elliptic curve
\[
E_{i\sqrt n}
=
\mathbb C/\bigl(\mathbb Z+i\sqrt n\,\mathbb Z\bigr)
\]
has complex multiplication by the order
\(\mathbb Z[i\sqrt n]\) of discriminant \(-4n\).
Consequently, classical results of complex multiplication, including the
Chowla--Selberg formula, express the singular value \(K[\sqrt n]\) in
terms of algebraic numbers and special values of the gamma function.

%
%
%

Specializing \eqref{eq:Kuznetsov-normalized-family} to the
singular modulus \(k(n)\), for which \(K'/K=\sqrt n\), gives
the following family of integral identities.

\begin{theorem}\label{Main2}
\label{thm:singular-modulus-integrals}
For every positive integer \(n\),
\[
\begin{aligned}
\int_0^\infty
\frac{x\,dx}{\cos x+\cosh(\sqrt n\,x)}
&+
\int_0^\infty
\frac{x\,dx}{\cosh x+\cos(\sqrt n\,x)}
\\[4pt]
&= K[\sqrt n]^2,
\end{aligned}
\]
where \(K[\sqrt n]=K(k(n))\).
\end{theorem}

\noindent
Thus every explicit evaluation of a singular elliptic period produces an
explicit Kuznetsov-type hyperbolic integral identity.

%
%
%
%
%
%
%
%
%
%
%
%
%
%
%
%
%
%
%
%

Classical beta-function evaluations of singular values include
\[
K[\sqrt3]
=
\frac{1}{2^{4/3}3^{1/4}}
B\!\left(\frac13,\frac13\right).
\]
More generally, singular values of this kind occur in the theory
of complex multiplication and in the Chowla--Selberg formula.
Now we work out the case \(n=2\).

\subsection{The Singular Modulus
\texorpdfstring{$k(2)$}{k(2)}}
\label{subsec:k2}

The singular modulus \(k(2)=\sqrt2-1\) satisfies
\[
\frac{K'(k(2))}{K(k(2))}=\sqrt2,
\]
so the corresponding CM point is \(\tau=i\sqrt2\).
The classical evaluation
\[
K[\sqrt2]
=
\frac{2^{1/4}(1+\sqrt2)}{8}
B\!\left(\frac38,\frac38\right)
\]
gives, using \(B(x,y)=\Gamma(x)\Gamma(y)/\Gamma(x+y)\),
\[
\begin{aligned}
K[\sqrt2]^2
&=
\frac{\sqrt2(1+\sqrt2)^2}{64}
B\!\left(\frac38,\frac38\right)^2
\\
&=
\frac{\sqrt2(1+\sqrt2)^2}{64}
\frac{\Gamma(\tfrac38)^4}{\Gamma(\tfrac34)^2}.
\end{aligned}
\]

Thus Theorem~\ref{thm:singular-modulus-integrals} yields
\[
\begin{aligned}
&\int_0^\infty
\frac{x\,dx}{\cos x+\cosh(\sqrt2\,x)}
+
\int_0^\infty
\frac{x\,dx}{\cosh x+\cos(\sqrt2\,x)}
\\[4pt]
&\qquad=K[\sqrt2]^2
=2.707895343588686\ldots .
\end{aligned}
\]

Unlike in the Gaussian case \(K'/K=1\), the two integrals are
distinct. Indeed, \(u\mapsto\cosh u-\cos u\) is strictly increasing
for \(u>0\), since \(\sinh u+\sin u>0\). Consequently,
\[
\cos x+\cosh(\sqrt2\,x)
>
\cosh x+\cos(\sqrt2\,x),
\qquad x>0,
\]
so the first integral is strictly smaller than the second.
The theorem evaluates their sum.

\subsection{The Singular Modulus 
\texorpdfstring{$k(3)$}{k(3)}}
\label{subsec:k3}

For \(n=3\),

\[
k(3)
=
\frac{\sqrt6-\sqrt2}{4}
=
\frac{\sqrt{2-\sqrt3}}{2}
=
\sin\frac{\pi}{12},
\]

and

\[
\frac{K'(k(3))}
     {K(k(3))}
=
\sqrt3.
\]

The associated CM point is

\[
\tau=i\sqrt3.
\]

A classical formula gives

\[
K[\sqrt3]
=
\frac1{2^{4/3}3^{1/4}}
B\!\left(\frac13,\frac13\right).
\]

Therefore

\[
K[\sqrt3]^2
=
\frac1{2^{8/3}\sqrt3}
B\!\left(\frac13,\frac13\right)^2.
\]

Consequently,

\[
\begin{aligned}
&
\int_0^\infty
\frac{x\,dx}
     {\cos x+\cosh(\sqrt3\,x)}
\\
&\qquad
+
\int_0^\infty
\frac{x\,dx}
     {\cosh x+\cos(\sqrt3\,x)}
\\
&=
\frac1{2^{8/3}\sqrt3}
B\!\left(\frac13,\frac13\right)^2.
\end{aligned}
\]

This identity corresponds to the CM elliptic curve

\[
E_{i\sqrt3}
=
\mathbb C/
\bigl(
\mathbb Z+i\sqrt3\,\mathbb Z
\bigr),
\]
and provides a second explicit example in which a Kuznetsov-type
hyperbolic integral is evaluated by a singular elliptic period.

More generally, every singular modulus gives rise to an identity of the
form
\[
A(\sqrt n)+B(\sqrt n)=K[\sqrt n]^2,
\]
where the right-hand side admits a CM evaluation in terms of algebraic
numbers and special values of the gamma function.

\subsection{Further Singular Moduli}

The first singular moduli include
\cite[p.~139]{Borwein}
and
\cite{Muzaffar}
\[
\begin{aligned}
k(1)
&=
\frac1{\sqrt2},
\\
k(2)
&=
\sqrt2-1,
\\
k(3)
&=
\frac{\sqrt6-\sqrt2}{4},
\\
k(4)
&=
3-2\sqrt2,
\\
k(5)
&=
\sqrt{\frac12-\sqrt{-2+\sqrt5}},
\\
k(6)
&=
-3-2\sqrt2+2\sqrt3+\sqrt6,
\\
k(22)
&=
-99-70\sqrt2+30\sqrt{11}+21\sqrt{22}.
\end{aligned}
\]

For each such value, Theorem~\ref{thm:singular-modulus-integrals}
gives an explicit evaluation

\[
\begin{aligned}
&
\int_0^\infty
\frac{x\,dx}
     {\cos x+\cosh(\sqrt n\,x)}
\\
&\qquad
+
\int_0^\infty
\frac{x\,dx}
     {\cosh x+\cos(\sqrt n\,x)}
=
K[\sqrt n]^2.
\end{aligned}
\]

Thus every explicit CM evaluation of a singular elliptic period
produces a corresponding Kuznetsov-type hyperbolic integral identity.
For higher class-number discriminants, such as \(n=22\), the period
\(K[\sqrt{22}]\) admits a Chowla--Selberg type expression involving
products of gamma values, leading to more elaborate hyperbolic integral
evaluations.

\section{Taylor Coefficients and Universal Differential Equations}
\label{Universal}

The moment identities obtained in
Corollary~\ref{cor:Kuznetsov-moments}
reduce the evaluation of Kuznetsov moments to the computation of higher
derivatives of Jacobi elliptic functions. Indeed,

\[
\frac12
\int_{-\infty}^{\infty}
\frac{x^m\,dx}
     {\cos(K\sqrt{x})+\cosh(K'\sqrt{x})}
=
(-1)^m
\left.
\frac{d^{2m+1}}{du^{2m+1}}
\left(
\frac{\operatorname{sn}(u,k)}
     {\operatorname{cd}(u,k)}
\right)
\right|_{u=0}.
\]

Hence, the problem of determining the complete moment sequence
for Kuznetsov's kernel becomes equivalent to determining the Taylor
coefficients of Jacobi elliptic functions.

This classical problem dates back to the nineteenth century~\cite{Andre1877} and admits
several remarkable approaches, ranging from inversion formulas and
special functions to differential operators and combinatorial
enumeration. Before introducing the universal differential equations
that arise in this setting, we briefly recall an elegant combinatorial
interpretation due to Dumont~\cite{Dumont1979, Dumont1981}, 
together with its origin in the work of Schett in the 
differential-operator framework.

\subsection{Schett's Differential Operator}

A significant development occurred in 1970 when Schett introduced a
sequence \((X_n)_{n\ge0}\) of polynomials in three variables, defined
recursively by

\[
X_0=x,
\qquad
X_n
=
yz\,\frac{\partial X_{n-1}}{\partial x}
+
zx\,\frac{\partial X_{n-1}}{\partial y}
+
xy\,\frac{\partial X_{n-1}}{\partial z},
\qquad (n\ge1).
\]

Schett showed that the Taylor coefficients of the Jacobi elliptic
functions \(\sn\), \(\cn\), and \(\dn\) arise as simple 
specializations of these polynomials. 
Later Dumont~\cite{Dumont1979, Dumont1981} gave a striking
combinatorial interpretation by showing that the Schett polynomials 
are generating polynomials for permutations classified according 
to statistics involving cycle peaks.

\medskip

We begin with the classical Legendre expansion.
The Legendre polynomials \((P_n)_{n\ge0}\) are 
defined by the generating function

\[
(1-2xz+z^2)^{-1/2}
=
\sum_{n=0}^{\infty}
P_n(x)z^n,
\qquad
|z|
<
\min
\left(
|x-\sqrt{x^2-1}|,
|x+\sqrt{x^2-1}|
\right).
\]

Substituting

\[
x=\frac{1+k^2}{2k},
\qquad
z=kt^2,
\]

yields

\begin{equation}
\label{Legendre1}
\frac1{\sqrt{(1-t^2)(1-k^2t^2)}}
=
\sum_{n=0}^{\infty}
k^n
P_n
\!\left(
\frac{k^2+1}{2k}
\right)
t^{2n}.
\end{equation}

Integrating term-by-term gives

\begin{equation}
\label{Legendre2}
u
=
\int_0^t
\frac{ds}
     {\sqrt{(1-s^2)(1-k^2s^2)}}
=
\sum_{n=0}^{\infty}
k^n
P_n
\!\left(
\frac{k^2+1}{2k}
\right)
\frac{t^{2n+1}}{2n+1}.
\end{equation}

Applying the Bürmann--Lagrange inversion formula
\cite[p.~128]{WW}
to \eqref{Legendre2} yields the classical expansion

\begin{align}
\sn(u,k)
&=
u
-\frac{1+k^2}{3!}u^3
+\frac{1+14k^2+k^4}{5!}u^5
-\frac{1+135k^2+135k^4+k^6}{7!}u^7
\nonumber
\\
&\quad
+\frac{1+1228k^2+5474k^4+1228k^6+k^8}{9!}u^9
-\cdots.
\label{LegendreSN}
\end{align}

\subsection{Dumont's interpretation}

Dumont has given a nice interpretation of the coefficients of
the above polynomials as numbers of permutations in the permutation
group on $n$ elements having a given number of odd cycle peaks 
and a given number of even cycle peaks: see Theorem in 
\cite[p.~1295]{Dumont1979}; also see Th\'eor\`eme~6.2 in
\cite[p.~18]{Dumont1981}.

\section{Two Fourier Series for the Lemniscatic Constant}

The lemniscatic constant admits two strikingly different
Fourier-series representations. The first originates in a remarkable
identity of Ramanujan and is naturally explained by the Fourier
expansion of the Jacobi elliptic function $\dn$ at the
self-complementary modulus. The second follows from Kummer's Fourier
series for $\log\Gamma$ evaluated at the rational argument
$x=\frac14$. These two formulas exhibit the lemniscatic period as a
meeting point of elliptic function theory, special functions, and
Fourier analysis.

\subsection{Ramanujan's Fourier Series Identity}

The identity first appeared in Ramanujan's notebooks. Recall that
\[
\varpi
=
2\int_0^1\frac{dt}{\sqrt{1-t^4}}
=
\frac{\Gamma(\frac14)^2}{2\sqrt{2\pi}}.
\]
Euler's reflection formula gives
\[
\Gamma\!\left(\frac14\right)
\Gamma\!\left(\frac34\right)
=
\pi\sqrt2.
\]
Consequently,
\[
\frac{2\Gamma(\frac34)^4}{\pi}
=
\frac{8\pi^3}{\Gamma(\frac14)^4}
=
\left(\frac{\pi}{\varpi}\right)^2.
\]
Ramanujan's identity \cite[Ch.~18, Entry~11]{Berndt3} may therefore be written as
\begin{equation}\label{Ramanujan}
\begin{aligned}
&\Biggl[
1+2\sum_{n=1}^{\infty}
\frac{\cos(n\theta)}{\cosh(n\pi)}
\Biggr]^{-2}
+
\Biggl[
1+2\sum_{n=1}^{\infty}
\frac{\cosh(n\theta)}{\cosh(n\pi)}
\Biggr]^{-2}
\\
&\hspace{4cm}
=
\frac{2\Gamma(\frac34)^4}{\pi}
=
\left(\frac{\pi}{\varpi}\right)^2,
\qquad |\Re(\theta)|<\pi .
\end{aligned}
\end{equation}
Although Ramanujan expressed the constant in terms of
$\Gamma(\frac34)$, its equivalent formulation in terms of the
lemniscatic period reveals a striking connection between the circular
constant $\pi$ and the lemniscatic constant $\varpi$, two periods
arising from different algebraic curves.

The identity admits a natural interpretation in terms of Jacobi
elliptic functions. The Fourier expansion of the Jacobi function
$\dn$ is (e.g., see \cite[p.~243]{Lawden}):
\begin{equation}\label{eq:dn-fourier}
\dn(z,k)
=
\frac{\pi}{2K}
\left(
1+
2\sum_{n=1}^{\infty}
\frac{\cos(n\pi z/K)}
     {\cosh(n\pi K'/K)}
\right),
\end{equation}
where
\[
K=K(k),
\qquad
K'=K(k'),
\qquad
k'=\sqrt{1-k^2},
\]
and $K(k)$ denotes the complete elliptic integral of the first kind.

A particularly important case is the self-complementary modulus
\[
k_1=\frac1{\sqrt2},
\qquad
k_1'=k_1.
\]
In what follows, we write
\[
K=K(k_1)=K\!\left(\frac1{\sqrt2}\right).
\]
The classical evaluations
(see, e.g., \cite[p.~103]{Lawden}) 
\[
K
=
\frac{\Gamma(\frac14)^2}{4\sqrt\pi},
\qquad
\varpi
=
\frac{\Gamma(\frac14)^2}{2\sqrt{2\pi}}
\]
show that
\begin{equation}\label{eq:varpi-K}
\varpi=\sqrt2\,K.
\end{equation}

Substituting $k=k_1$ and $z=K\theta/\pi$ into
\eqref{eq:dn-fourier} yields
\begin{equation}\label{eq:Ramanujan-dn-first}
1+
2\sum_{n=1}^{\infty}
\frac{\cos(n\theta)}{\cosh(n\pi)}
=
\frac{2K}{\pi}\,
\dn\!\left(\frac{K}{\pi}\theta,k_1\right).
\end{equation}
Replacing $\theta$ by $i\theta$ gives
\begin{equation}\label{eq:Ramanujan-dn-second}
1+
2\sum_{n=1}^{\infty}
\frac{\cosh(n\theta)}{\cosh(n\pi)}
=
\frac{2K}{\pi}\,
\dn\!\left(\frac{iK}{\pi}\theta,k_1\right).
\end{equation}

Since \eqref{eq:varpi-K} gives
\[
\left(\frac{\pi}{\varpi}\right)^2
=
\frac{\pi^2}{2K^2},
\]
substitution of \eqref{eq:Ramanujan-dn-first} and
\eqref{eq:Ramanujan-dn-second} into \eqref{Ramanujan} shows that
Ramanujan's identity is equivalent to
\[
\frac{\pi^2}{4K^2}
\left[
\dn^{-2}\!\left(\frac{K}{\pi}\theta,k_1\right)
+
\dn^{-2}\!\left(\frac{iK}{\pi}\theta,k_1\right)
\right]
=
\frac{\pi^2}{2K^2}.
\]
Thus it suffices to prove
\begin{equation}\label{Lawden2}
\dn^{-2}(u,k_1)+\dn^{-2}(iu,k_1)=2.
\end{equation}

By Jacobi's imaginary transformation
\cite[p.~39]{Lawden},
\[
\dn(iu,k)=\dc(u,k'),
\qquad
\dc(u,k)=\frac{\dn(u,k)}{\cn(u,k)}.
\]
Since $k_1'=k_1$, it follows that
\[
\dn(iu,k_1)=\dc(u,k_1).
\]
Consequently,
\[
\begin{aligned}
\dn^{-2}(u,k_1)+\dn^{-2}(iu,k_1)
&=
\frac{1}{\dn^2(u,k_1)}
+
\frac{1}{\dc^2(u,k_1)}
\\
&=
\frac{1}{\dn^2(u,k_1)}
+
\frac{\cn^2(u,k_1)}{\dn^2(u,k_1)}
\\
&=
\frac{1+\cn^2(u,k_1)}
     {\dn^2(u,k_1)}
\\
&=
\frac{2-\sn^2(u,k_1)}
     {\dn^2(u,k_1)}.
\end{aligned}
\]
Here we have used the elementary identity
\[
\sn^2(u,k)+\cn^2(u,k)=1.
\]
Moreover,
\[
\dn^2(u,k)+k^2\sn^2(u,k)=1.
\]
Since $k_1^2=\frac12$, this becomes
\[
\dn^2(u,k_1)+\frac12\sn^2(u,k_1)=1,
\]
or equivalently,
\[
2\dn^2(u,k_1)+\sn^2(u,k_1)=2.
\]
Therefore
\[
2-\sn^2(u,k_1)=2\dn^2(u,k_1),
\]
and hence
\[
\dn^{-2}(u,k_1)+\dn^{-2}(iu,k_1)
=
\frac{2\dn^2(u,k_1)}{\dn^2(u,k_1)}
=
2.
\]
This proves \eqref{Lawden2}, and hence Ramanujan's identity.

Since the modulus $k_1=1/\sqrt2$ is self-complementary, the
corresponding elliptic functions belong to the lemniscatic case. It is
therefore natural to reinterpret Ramanujan's identity in terms of the
lemniscatic functions $\slc$ and $\cl$, defined locally by
\[
z
=
\int_0^{\slc \, z}\frac{dt}{\sqrt{1-t^4}}
=
\int_{\cl \, z}^{1}\frac{dt}{\sqrt{1-t^4}}.
\]
They satisfy the fundamental relation
\begin{equation}\label{eq:lemniscatic-fundamental}
\cl^2 z+\slc^2 z+\cl^2 z\,\slc^2 z=1.
\end{equation}
Consequently, the parametrization
\[
(x,y)=\bigl(\cl \, z,\slc \, z\bigr)
\]
uniformizes the lemniscatic curve
\[
L:\quad x^2+y^2+x^2y^2=1.
\]

Define
\begin{equation}\label{eq:R-definition}
R(s)
=
\frac{\pi}{\varpi\sqrt2}
\sum_{n\in\mathbb Z}
\frac{\cos(2n\pi s/\varpi)}{\cosh(n\pi)}.
\end{equation}
Since the summand is even in $n$, this may equivalently be written as
\[
R(s)
=
\frac{\pi}{\varpi\sqrt2}
\left(
1+
2\sum_{n=1}^{\infty}
\frac{\cos(2n\pi s/\varpi)}{\cosh(n\pi)}
\right).
\]
On taking
\[
\theta=\frac{2\pi s}{\varpi}
\]
in \eqref{eq:Ramanujan-dn-first}, and using
$\varpi=\sqrt2\,K$, we obtain
\[
R(s)
=
\dn(\sqrt2\,s,k_1).
\]
Similarly,
\[
R(is)
=
\dn(i\sqrt2\,s,k_1).
\]
Thus Ramanujan's identity assumes the particularly simple form
\begin{equation}\label{eq:R-Pythagorean}
R(s)^{-2}+R(is)^{-2}=2,
\qquad
|\Re(s)|<\frac{\varpi}{\sqrt2},
\quad
|\Im(s)|<\frac{\varpi}{\sqrt2}.
\end{equation}

Identity \eqref{eq:R-Pythagorean} may be viewed as a lemniscatic
analogue of the classical Pythagorean identity
\[
\cos^2 t+\sin^2 t=1.
\]
Indeed, the circular functions provide the parametrization
\[
(x,y)=(\cos t,\sin t)
\]
of the unit circle
\[
x^2+y^2=1,
\]
and the Pythagorean identity is simply the equation of the circle
written in terms of this parametrization.

The lemniscatic functions play an analogous role for the curve
\begin{equation}\label{diary}
C:\quad x^2+y^2+x^2y^2=1.
\end{equation}
Substituting
\[
x=\cl \, s,
\qquad
y=\slc \, s
\]
into the defining equation of $C$ yields
\[
\cl^2 s+\slc^2 s+\cl^2 s\,\slc^2 s=1,
\]
which is the natural lemniscatic counterpart of the Pythagorean
identity.

There is, however, a deeper analogy. The functions $\cos t$ and
$\sin t$ are transformed into one another by a quarter-turn of the
circle:
\[
\sin t=\cos\!\left(t-\frac{\pi}{2}\right).
\]
The identity
\[
\cos^2 t+\sin^2 t=1
\]
therefore reflects the rotational symmetry of the circle.

In the lemniscatic setting, the square period lattice possesses an
analogous fourfold symmetry, represented analytically by
\[
u\longmapsto iu.
\]
Because the modulus $k_1=1/\sqrt2$ is self-complementary, Jacobi's
imaginary transformation converts $\dn(iu,k_1)$ into an elliptic
function with the same modulus. The resulting relation
\[
\dn^{-2}(u,k_1)+\dn^{-2}(iu,k_1)=2
\]
is an elliptic counterpart of the Pythagorean identity.

Equivalently, the pair
\[
\bigl\{R(s)^{-1},R(is)^{-1}\bigr\}
\]
plays a role analogous to that of the classical pair
\[
\{\cos t,\sin t\}.
\]
In this sense, Ramanujan's identity
\[
R(s)^{-2}+R(is)^{-2}=2
\]
may be regarded as a Fourier-theoretic manifestation of the fourfold
symmetry of the square lattice, just as the Pythagorean identity
reflects the rotational symmetry of the circle.

Ramanujan's identity expresses the lemniscatic constant through a
Fourier expansion arising from elliptic functions. A different
Fourier representation, originating in the theory of the gamma
function, is obtained from Kummer's Fourier series for
$\log\Gamma$. Remarkably, both expansions lead to explicit formulas
for the same period $\varpi$.

\subsection{Gauss's Last Diary Entry and the Lemniscatic Curve}
\label{sec:gauss-lemniscatic-curve}

The relation~\eqref{diary}
\[x^2+y^2+x^2y^2=1
\]
appears in the final entry of Gauss's mathematical diary,
dated 9 July 1814 \cite[entry~146, p.~33]{GaussTagebuch}.
Gauss recorded an observation, obtained by induction, linking
biquadratic residues with the lemniscatic functions. In modern
terms, let \(p=a^2+b^2\) be a rational prime with \(p\equiv1\pmod4\),
and choose a Gaussian prime \(\pi=a+bi\) above \(p\) such that
\[
\pi\equiv1\pmod{2+2i}.
\]
Gauss observed that the number of solutions to \eqref{diary} modulo \(\pi\), including the four
points at infinity that he explicitly listed, is
\[
(a-1)^2+b^2
=
\operatorname{N}_{\mathbb Q(i)/\mathbb Q}(\pi-1)
=
p+1-2a.
\]
Since \(\mathbb Z[i]/(\pi)\cong\mathbb F_p\), this is the point
count on the smooth projective model over \(\mathbb F_p\).
The affine count is smaller by four. For modern accounts of
the observation and its proof, see
\cite[Chap.~10]{Lemmermeyer2000} and \cite{Oort2016}.

\subsubsection{The birational transformation.}
Let \(C\) be the affine curve \eqref{diary}.
Writing its equation as
\[
(1+x^2)y^2=1-x^2
\]
and multiplying by \(1+x^2\), we obtain
\[
\bigl((1+x^2)y\bigr)^2=1-x^4.
\]
Thus the substitution
\begin{equation}
\label{eq:gauss-birational-map}
w=(1+x^2)y,
\qquad
y=\frac{w}{1+x^2}
\end{equation}
gives a birational equivalence over \(\mathbb Q\) between \(C\)
and the lemniscatic quartic
\begin{equation}
\label{eq:gauss-lemniscatic-quartic}
D:\qquad w^2=1-x^4.
\end{equation}
The maps in \eqref{eq:gauss-birational-map} are inverse on
the open sets where \(1+x^2\ne0\). In particular, the two
affine models are not identified point for point by these maps,
but their smooth projective models are isomorphic.
The same change of variables applies over fields of
characteristic different from \(2\)
\cite[\S~10.1]{Lemmermeyer2000}.

The four points at infinity listed by Gauss are especially
transparent in the closure of \(C\) in
\(\mathbb P^1\times\mathbb P^1\). Setting the first coordinate
equal to infinity gives \(y^2=-1\), and setting the second
equal to infinity gives \(x^2=-1\). Over a field containing
\(i\), the four points are therefore
\[
(\infty,i),\quad(\infty,-i),\quad(i,\infty),\quad(-i,\infty).
\]
On the smooth model of \(D\), the last two correspond to
the affine points \((i,0)\) and \((-i,0)\). The first two
lie over \(x=\infty\), where the coordinate \(w/x^2\)
takes the values \(i\) and \(-i\).

\paragraph{The lemniscatic differential.}
The change of variables also identifies the differentials
\[
\frac{dx}{(1+x^2)y}
=
\frac{dx}{w}.
\]
Consequently, on the real branch with \(w>0\) and \(0\leq x<1\),
the integral from \(0\) to \(x\) is
\[
F(x)=\int_0^x\frac{dt}{\sqrt{1-t^4}}.
\]
This is the integral inverted by the lemniscatic sine. Its
relation to the symmetric equation \eqref{diary}
can be seen directly. Let \(A=F(1)\), and write
\(\operatorname{sl}=F^{-1}\) on \([0,A]\). For \(0<x<1\),
take the positive solution
\[
y=\sqrt{\frac{1-x^2}{1+x^2}}.
\]
A direct differentiation gives
\[
\frac{dy}{\sqrt{1-y^4}}
=
-\frac{dx}{\sqrt{1-x^4}}.
\]
Since \(y\to1\) as \(x\to0\), it follows that
\(F(x)+F(y)=A\). Thus, with \(u=F(x)\),
\[
x=\operatorname{sl}(u),
\qquad
y=\operatorname{sl}(A-u).
\]
In other words, \\eqref{diary} is the algebraic
relation between the lemniscatic sine and cosine, just as
\(x^2+y^2=1\) is the relation between the ordinary sine and
cosine.

\paragraph{The Gaussian CM model.}
A Weierstrass model over \(\mathbb Q\) is obtained by setting
\[
U=2\frac{1+x}{1-x},
\qquad
V=\frac{4w}{(1-x)^2}.
\]
Substitution in \eqref{eq:gauss-lemniscatic-quartic} gives
\[
V^2=U^3+4U,
\qquad
\frac{dU}{V}=\frac{dx}{w}.
\]
The inverse rational map is
\[
x=\frac{U-2}{U+2},
\qquad
w=\frac{4V}{(U+2)^2}.
\]
Over \(\mathbb Q(i)\), the further change of variables
\(U=2iX\), \(V=(1+i)^3Y\) gives the familiar model
\[
Y^2=X^3-X.
\]
The automorphism \((X,Y)\mapsto(-X,iY)\) fixes the identity
and acts by multiplication by \(i\) on the invariant
differential. Over \(\mathbb C\), the resulting elliptic curve
has \(j=1728\) and is isomorphic to the Gaussian elliptic curve
\[
E_i=\mathbb C/(\mathbb Z+i\mathbb Z),
\]
with complex multiplication by \(\mathbb Z[i]\).
This identifies the curve behind Gauss's point count with the
same complex elliptic curve that underlies the lemniscatic
period in the preceding analysis.

In modern terminology, \eqref{diary} is already
in Edwards form:
\[
x^2+y^2=1+d\,x^2y^2,
\qquad d=-1.
\]
For the modern normal form and its relation to theta
parametrizations and addition laws, see \cite{Edwards2007}.
\subsection{Kummer's Fourier Series for 
\texorpdfstring{$\log\Gamma$}{log Gamma}}

The gamma function is characterized by two remarkable expansions.
The first is Weierstrass's product
\[
\frac{1}{\Gamma(z)}
=
ze^{\gamma z}
\prod_{n=1}^{\infty}
\left(1+\frac{z}{n}\right)e^{-z/n},
\]
which exhibits the zero set of $1/\Gamma$. The second is Kummer's
Fourier expansion \cite[p.~23]{EMOT}
\begin{equation}\label{eq:Kummer-Fourier}
\log\Gamma(x)
=
\frac12\log(2\pi)
+
\sum_{n=1}^{\infty}
\left(
\frac{\cos(2\pi nx)}{2n}
+
\frac{\gamma+\log(2\pi n)}{\pi n}
\sin(2\pi nx)
\right),
\qquad 0<x<1,
\end{equation}
which reveals the harmonic structure of $\log\Gamma$ on the unit
interval.

Now we specialize \eqref{eq:Kummer-Fourier} to $x=\frac14$. The
cosine contribution is
\[
\begin{aligned}
\sum_{n=1}^{\infty}
\frac{\cos(n\pi/2)}{2n}
&=
\sum_{m=1}^{\infty}
\frac{(-1)^m}{4m}
\\
&=
-\frac14\log2.
\end{aligned}
\]
For the sine contribution, only the odd indices occur, and
\[
\sin\!\left(\frac{(2m+1)\pi}{2}\right)=(-1)^m.
\]
Hence
\[
\begin{aligned}
&\sum_{n=1}^{\infty}
\frac{\gamma+\log(2\pi n)}{\pi n}
\sin\!\left(\frac{n\pi}{2}\right)
\\
&\qquad
=
\frac1\pi
\sum_{m=0}^{\infty}
\frac{(-1)^m
\bigl(\gamma+\log(2\pi)+\log(2m+1)\bigr)}
     {2m+1}.
\end{aligned}
\]
Using
\[
\sum_{m=0}^{\infty}\frac{(-1)^m}{2m+1}
=
\frac{\pi}{4},
\]
we obtain
\[
\begin{aligned}
&\sum_{n=1}^{\infty}
\frac{\gamma+\log(2\pi n)}{\pi n}
\sin\!\left(\frac{n\pi}{2}\right)
\\
&\qquad
=
\frac14\bigl(\gamma+\log(2\pi)\bigr)
+
\frac1\pi
\sum_{m=0}^{\infty}
\frac{(-1)^m\log(2m+1)}{2m+1}.
\end{aligned}
\]
Substitution into \eqref{eq:Kummer-Fourier} therefore gives
\begin{equation}\label{eq:Kummer-quarter}
\log\Gamma\!\left(\frac14\right)
=
\frac14\gamma
+\frac12\log2
+\frac34\log\pi
+
\frac1\pi
\sum_{m=0}^{\infty}
\frac{(-1)^m\log(2m+1)}{2m+1}.
\end{equation}
On the other hand, the relation
\[
\varpi
=
\frac{\Gamma(\frac14)^2}{2\sqrt{2\pi}}
\]
is equivalent to
\[
\Gamma\!\left(\frac14\right)
=
2\sqrt{\frac{\pi\varpi}{\sqrt2}}.
\]
Taking logarithms gives
\begin{equation}\label{eq:gamma-varpi-log}
\log\Gamma\!\left(\frac14\right)
=
\frac12\log\varpi
+
\frac12\log\pi
+
\frac34\log2.
\end{equation}
Equating \eqref{eq:Kummer-quarter} and
\eqref{eq:gamma-varpi-log}, and simplifying, yields
\begin{equation}\label{Nielsen}
\log\varpi
=
\frac12\gamma
-\frac12\log2
+\frac12\log\pi
+
\frac{2}{\pi}
\sum_{m=0}^{\infty}
\frac{(-1)^m\log(2m+1)}{2m+1}.
\end{equation}
Since the term corresponding to $m=0$ vanishes, the sum may
equivalently be started at $m=1$. Exponentiating \eqref{Nielsen}, we obtain
\begin{equation}\label{eq:varpi-Kummer-product}
\varpi
=
\sqrt{\frac{\pi}{2}}\,
e^{\gamma/2}
\exp\!\left(
\frac{2}{\pi}
\sum_{m=0}^{\infty}
\frac{(-1)^m\log(2m+1)}{2m+1}
\right).
\end{equation}
Equivalently,
\[
\varpi
=
\sqrt{\frac{\pi}{2}}\,
e^{\gamma/2}
\prod_{m=0}^{\infty}
(2m+1)^{\frac{2(-1)^m}{\pi(2m+1)}}.
\]

Thus the lemniscatic period
\[
\varpi
=
2\int_0^1\frac{dt}{\sqrt{1-t^4}}
\]
may be recovered from Kummer's Fourier expansion of $\log\Gamma$ at
the special value $x=\frac14$. Together with Ramanujan's identity,
formula \eqref{eq:varpi-Kummer-product} gives a second
Fourier-theoretic representation of the lemniscatic constant. The
first arises from the Fourier expansion of a Jacobi elliptic function
at the self-complementary modulus, whereas the second arises from the
harmonic analysis of $\log\Gamma$ at a rational argument. Many other expressions for the lemniscatic constant 
are collected in \cite{Todd1975, Todd}.

\section{ paperfolding sequence and the lemniscatic constant }

\subsection{Introducing \texorpdfstring{$m$}{m}-clovers} 

First we recall the definition of $m$-clovers
(see \cite{Cox-Shurman} or \cite{Hyde}).

\medskip

\begin{defn}\label{clover-varpi}
Let $m$ be a positive integer. The $m$-clover curve is 
defined by its polar equation
\begin{equation}\label{eq:clover}
r^{m/2} = \cos\left(\frac{m}{2}\theta\right).
\end{equation}
We let $\varpi_m$ denote the arc length of the principal leaf
of the $m$-clover, namely the arc defined by
$$
r^{m/2} = \cos\left(\frac{m}{2}\theta\right) \ \ 
\left(0 \leq r \leq 1, \ -\frac{\pi}{m} 
\leq \theta \leq \frac{\pi}{m}\right).
$$
\end{defn}

\begin{remark}
In \cite{Shinohara1, Shinohara2, Shinohara3}
$2m$-clovers are called {\it leaf functions}.
\end{remark}
As proved in \cite{Cox-Shurman} or \cite{Hyde}, $\varpi_m$,
the length of the principal leaf of the $m$-clover satisfies
\begin{equation}\label{Hyde0}
\varpi_m = 2\int_0^1 \frac{1}{\sqrt{1-t^m}}\,dt.
\end{equation}

Also the following expression for $\varpi_m$ is given in 
\cite{Hyde}.
\begin{theorem}[Thm.\ 3.3, p.~241 in \cite{Hyde}]
\begin{equation}\label{hyde}\varpi_m= \frac{2(m+2)}{m} \prod_{n=1}^{\infty} \frac{2n(2mn+m+2)}{(2n+1)(2mn+2)}\cdot
\end{equation}
\end{theorem}
Note that Equation~(\ref{hyde}) can also be obtained from
Equation~(\ref{Hyde0}) by expressing $\varpi_m$ as a beta 
integral as in \cite[p.\ 687]{Cox-Shurman}:
\begin{equation}\label{omega-gamma}
\varpi_m = 2\sqrt{\pi} \frac{\Gamma\left(\frac{1}{m}+1\right)}{\Gamma\left(\frac{1}{m}+\frac{1}{2}\right)}
\end{equation}
and by using \cite[Section~12.13]{WW}.

\bigskip

\begin{remark}
(i) Equation~(\ref{hyde}) is an extension of 
the well-known Wallis infinite product for $\pi$:
\[
\pi = 4 \prod_{n=1}^{\infty} \frac{2n(2n+2)}{(2n+1)^2}
\ \ \ \ \text{(note that $\pi = \varpi_2$).}
\]

Likewise we could obtain an expansion of $\log \varpi_m$ by 
using an expansion similar to \eqref{Nielsen}.  

(ii) For general relations between lengths of certain
curves given by their polar equations, values of the beta 
function, and the Gauss hypergeometric function, the reader 
can consult \cite{Ogawa-Kamata}.
\end{remark}

(iii) Looking at the power series expansions of generalized 
trigonometric functions, we see that the number
$\varpi_{p,q}$, is a ``lemniscate-like constant''
in the sense of \cite{Campbell, Campbell-Chu},
i.e.,  a number of the form
$$
\sum_{n \geq 0}\frac{1}{4}\binom{2n}{n} \frac{f_n}{4n+1}
\ \ \text{or} \ \
\sum_{n \geq 0}\frac{1}{4}\binom{2n}{n} \frac{f_n}{4n+3}
$$
``for a suitable sequence $(f_n) : {\mathbb N}_0 \to 
{\mathbb C}$, e.g., so that the evaluation of $f_n$ does 
not contain a factor that cancels with $\binom{2n}{n}$
or $(\frac{1}{4})^n$, or with $\frac{1}{4n+1}$ or 
$\frac{1}{4n+3}$ in the former and latter cases, 
respectively'' (\cite[p.~846]{Campbell-Chu}).

The regular paperfolding sequence $(\varepsilon_n)_{n \geq 0}$
is obtained by iteratively folding a strip of paper on itself
(see, e.g. \cite{Folds}, where we replace $\vee$ with
$+1$ and $\wedge$ with $-1$).
It can be recursively defined by:
\begin{equation}\label{def:paperfolding}
\forall n \geq 0, \ \ \varepsilon_{2n} = (-1)^n, \ \ \ \
\varepsilon_{2n+1} = \varepsilon_n.
\end{equation}
The first author proved \cite[Remark\,1,~p.~100]{Allouche} 
a relation between the lemniscate constant and the (regular) 
paperfolding sequence $(\varepsilon_n)_n$. Using the 
equality (see, e.g., \cite[p.~373]{Chowla-Selberg}):
$$
\int_0^{\pi/2} \frac{dt}{\sqrt{1 - (\sin^2 t)/2}} = \frac{\Gamma(1/4)^2}{4 \sqrt{\pi}}
$$
the relation reads
\begin{proposition}[\cite{Allouche}]\label{pliage}
\[\prod_{n\geq 1}\left( \frac{2n}{2n+1}\right)^{\varepsilon_n}
= 
\frac{\Gamma(1/4)^2}{8\sqrt{2\pi}}
=
\frac{1}{2}\int_0^{\frac{\pi}{2}} \frac{d \varphi}{\sqrt{2-\sin^2 \varphi}}
= 
\frac{1}{2}\int_0^1 \frac{1}{\sqrt{1-t^4}} dt.
\]
\end{proposition}
where the last equality is easily obtained by writing
$$
\frac{1}{2}\int_0^{\frac{\pi}{2}} 
\frac{d \varphi}{\sqrt{2-\sin^2 \varphi}}
= 
\frac{1}{2}\int_0^{\frac{\pi}{2}} 
\frac{d \varphi}{\sqrt{1+\cos^2 \varphi}}
=
\frac{1}{2}\int_0^1 \frac{1}{\sqrt{1-t^4}} dt.
$$
In other words, we have
$$
\prod_{n\geq 1}\left( \frac{2n}{2n+1}\right)^{\varepsilon_n}
= 
\frac{1}{4} \varpi_4.
$$
This equality between an infinite product involving the 
regular paperfolding sequence and the arc length of the 
principal leaf of a clover might seem to be a mere 
coincidence, but we will see that it is a particular case 
of a more general equality, where $\varpi_4$ is replaced 
with $\varpi_{2d}$, and $(\varepsilon_n)$ by $(\xi^{(d)}(n))$ defined below.

\subsection{A generalized paperfolding sequence}

As recalled in the introduction, the regular paperfolding
sequence can be defined by Equation~(\ref{def:paperfolding}),
namely
$$
 \varepsilon_{2n} = (-1)^n, \ \ \ \
\varepsilon_{2n+1} = \varepsilon_n,\qquad n\geq 0.
$$
A generalization of this sequence is given in the following
definition.
\begin{definition}
Let $d$ be an integer $\geq 2$. 
We define the sequence $(\xi^{(d)}(n))_{n \geq 0}$ by:
$$
\begin{array}{llll}
\xi^{(d)}(dn) &=& (-1)^n, \ 
& \geq 0;~~~~ \qquad n\geq 0, \\
\xi^{(d)}(dn+j) &=& \xi^{(d)}(n), 
&n \geq 0,\qquad n\geq 0, \; 1\leq j \leq d-1. \\
\end{array}
$$
\end{definition}
\begin{remark}
Note that $\xi^{(2)}$ is precisely the usual regular
paperfolding sequence. For all $d \geq 2$ the sequence 
$\xi^{(d)}$ is easily shown to be $d$-automatic (for 
more on automatic sequences, see, e.g., \cite{All-Shal}), 
and Toeplitz (for more on Toeplitz sequences, see, e.g., 
\cite{Jacobs-Keane, Williams, All-Bacher}).
For other sequences generalizing the paperfolding sequence,
and associated with ``really folding'' a strip of paper,
see \cite{Raza, Koskas, Bercoff, Wen-Wen}.
\end{remark}

We need two propositions to ensure that some infinite 
products involving $\xi^{(d)}$ are convergent. The first
statement is classical. The second statement mimics and
generalizes \cite[Proposition~3]{Allouche} and 
\cite[Lemma~1]{Allouche}.

\medskip
For the following proposition we refer to \cite[Sections~12--13, pp.~238--239]{WW}

\begin{proposition}\label{gamma}
Let $d \ge 1$ be an integer, and let $(a_i)_{1 \le i \le d}$ and $(b_j)_{1 \le j \le d}$ be complex numbers such that none of the $a_i$ or $b_j$ lies in $\{0,-1,-2,\ldots\}$. 
Assume that
\[
\sum_{i=1}^d a_i = \sum_{j=1}^d b_j.
\]
Then
\[
\prod_{n=0}^{\infty}
\frac{(n+a_1)\cdots(n+a_d)}{(n+b_1)\cdots(n+b_d)}
=
\frac{\Gamma(b_1)\cdots\Gamma(b_d)}
{\Gamma(a_1)\cdots\Gamma(a_d)}.
\]
\end{proposition}

\medskip

\begin{proposition} \label{for-convergence} Let \(d\ge 2\) be an integer, and let \(\xi^{(d)}\) be defined as above. Define the summatory function \[ S_d(n) := \sum_{0\le k<n}\xi^{(d)}(k). \] Then \[ S_d(n) = O\!\left( n^{\frac{\log(d-1)}{\log d}} \log n \right). \] Consequently, if \(f:\mathbb R\to\mathbb C\) satisfies \[ f(x) = O\!\left(\frac1x\right) \qquad\text{and}\qquad f(x+1)-f(x) = O\!\left(\frac1{x^2}\right) \] as \(x\to\infty\), then the series \[ \sum_{n=0}^{\infty} \xi^{(d)}(n)f(n) \] converges. Similarly, if \(g:\mathbb R_{>0}\to\mathbb R_{>0}\) satisfies \[ g(x) = 1+O\!\left(\frac1x\right) \qquad\text{and}\qquad \frac{g(x+1)}{g(x)} = 1+O\!\left(\frac1{x^2}\right) \] as \(x\to\infty\), then the infinite product \[ \prod_{n=1}^{\infty} g(n)^{\xi^{(d)}(n)} \] converges. \end{proposition}

\begin{proof}

(i) \ Define 
$
\displaystyle
\{n \bmod 2\} = \begin{cases} 
0 \ \text{if $n$ is even;} \\
1 \ \text{if $n$ is odd.}
\end{cases}
$

One can write:
\begin{align*}
S_d(dn) &= \sum_{0 \leq k < dn} \xi^{(d)}(k) = 
\sum_{0 \leq j \leq d-1} \
\sum_{0 \leq k < n} \xi^{(d)}(dk+j)
\\
&= \sum_{0 \leq k < n} (-1)^k +
\sum_{1 \leq j \leq d-1} \
\sum_{0 \leq k < n}\xi^{(d)}(dk+j) \\
&=
\{n \bmod 2\} +
\sum_{1 \leq j \leq d-1} \
\sum_{0 \leq k < n}\xi^{(d)}(k) 
\\
&= \{n \bmod 2\}  + (d-1)S_d(n).
\end{align*}
Hence, for all $j \in [0, d-1]$, we have
\begin{align*}
S_d(dn+j) &= S_d(dn) + \xi^{(d)}(dn) + \xi^{(d)}(dn+1) + \ldots+ \xi^{(d)}(dn+j-1) \\
&= \{n \bmod 2\} + (d-1)S_d(n) + 
\sum_{0 \leq i \leq j-1} \ \xi^{(d)}(dn+i).
\end{align*}
So that, for all $j \in [0, d-1]$, we have
\begin{equation}\label{bound1}
|S_d(dn+j)| \leq d + (d-1) |S_d(n)|.
\end{equation}
Now we prove by induction on $t$ that, if 
$n = \sum_{0 \leq j \leq t} a_jd^j$, with $a_j \in [0, d-1]$ 
for all $j$ and $a_t \neq 0$, then
\begin{equation}\label{bound2}
|S_d(n)| \leq (1 + dt)(d-1)^{t+1}.
\end{equation}
This inequality is clearly true for $t=0$. 
Namely, if $n=a_0$ with $0 < a_0 \leq d-1$, then
$|S_d(a_0)| = \left|\displaystyle\sum_{0 \leq k < a_0} \xi^{(d)}(k)\right|
\leq a_0 \leq d-1.$
Now suppose that the inequality is true for some $t$, 
and let $n = \sum_{0 \leq j \leq t+1} a_j d^j$, with 
$a_{t+1} \neq 0$. 
Write $n = a_0 + d(\sum_{1 \leq j \leq t+1} a_j d^{j-1})$,
i.e., $n = a_0 + d (\sum_{0 \leq i \leq t} a_{i+1} d^i)$, 
then applying Inequality~(\ref{bound1}) and the induction
hypothesis, we obtain
\begin{align*}
|S_d(n)| &= \left|S_d\left(a_0 + d\left(\sum_{1 \leq j \leq t+1}a_j d^{j-1}\right)\right)\right| \\
&\leq d + (d-1)\left|S_d\left(\sum_{1 \leq j \leq t+1}a_j d^{j-1}\right)\right| \\
&\leq d + (1 + dt)(d-1)^{t+2} \\
&\leq d(d-1)^{t+2} + (1 + dt)(d-1)^{t+2} \\
&\leq (1 + d(t+1))(d-1)^{t+2}
\end{align*}
which finishes the proof of Inequality~(\ref{bound2}).

\smallskip

Now, if $n = \sum_{0 \leq j \leq t} a_j d^j$, with 
$a_t \neq 0$, then $d^t \leq n < d^{t+1}$, 
thus $t = \lfloor(\vlog n)/(\vlog d)\rfloor 
\leq (\vlog n)/(\vlog d)$, we have
$$
S_d(n) = O(t(d-1)^t) = 
O(n^{\frac{\vlog(d-1)}{\vlog d}}\vlog n).
$$

(ii) and (iii) \ It suffices to prove (ii) and to apply
the result with $f = \vlog g$ to obtain (iii).
\begin{align*}
\sum_{1 \leq k < n} \xi^{(d)}(k) f(k) &=
\sum_{1 \leq k < n} (S_d(k+1) - S_d(k))f(k) \\
& = \sum_{2 \leq j < n+1} S_d(j) f(j-1) - 
\sum_{1 \leq k < n} S_d(k)f(k) \\
&= \sum_{2 \leq k < n} S_d(k) (f(k-1) - f(k))
- S_d(1)f(1) + S_d(n) f(n-1).
\end{align*}
When $n$ tends to infinity, the hypotheses $|f(x)| = O(1/x)$ 
and $|f(x+1) - f(x)| = O(1/x^2)$, and the property 
$S_d(n) = O(n^{\frac{\vlog(d-1)}{\vlog d}}\vlog n)$
proved in (i) above, together imply that $S_d(n)f(n - 1)$ 
tends to $0$, and that the series
$\sum_{2 \leq k < n} S_d(k) (f(k-1) - f(k))$ converges.
Hence the series $\sum \xi^{(d)}(n) f(n)$ converges.
\end{proof}
Now we are ready to state a theorem that generalizes
Proposition~\ref{pliage} above. (Recall that the $m$-clover 
constant $\varpi_m$ is defined in Equality~(\ref{Hyde0}) 
above.)

\begin{theorem}\label{general} 
When $m$ is an even integer, say $m = 2d$, the $m$-clover 
constant $\varpi_m$ can be expressed in terms of an infinite 
product with exponents $\xi^{(d)}(n)$:
\begin{equation}\label{main}
\varpi_{2d} = 2d \prod_{n \geq 1}  \left(\frac{2n}{2n+1}\right)^{\xi^{(d)}(n)}.
\end{equation}
\end{theorem}

\begin{proof}
We have
\begin{align*}  
\prod_{n \geq 1} \left(\frac{n}{n+1}\right)^{\xi^{(d)}(n)}
&= \
\prod_{n \geq 1} \left(\frac{dn}{dn+1}\right)^{\xi^{(d)}(n)} 
\prod_{1 \leq j \leq d-1} \ \prod_{n \geq 0}
\left(\frac{dn+j}{dn+j+1}\right)^{\xi^{(d)}(dn+j)} \\
&= \
\prod_{n \geq 1} \left(\frac{dn}{dn+1}\right)^{(-1)^n} 
\prod_{1 \leq j \leq d-1} \ \prod_{n \geq 0}
\left(\frac{dn+j}{dn+j+1}\right)^{\xi^{(d)}(n)} \\
&= \
\prod_{n \geq 1} \left(\frac{dn}{dn+1}\right)^{(-1)^n} \
\prod_{n \geq 0} \ \prod_{1 \leq j \leq d-1}
\left(\frac{dn+j}{dn+j+1}\right)^{\xi^{(d)}(n)} \\
&= \
\prod_{n \geq 1} \left(\frac{dn}{dn+1}\right)^{(-1)^n} \
\prod_{n \geq 0}\left(\frac{dn+1}{dn+d}\right)^{\xi^{(d)}(n)}
\\
&= \ \prod_{n \geq 1} \left(\frac{dn}{dn+1}\right)^{(-1)^n} \
\left(\frac{1}{d}\prod_{n \geq 1}\left(\frac{dn+1}{dn+d}\right)^{\xi^{(d)}(n)}\right).
\end{align*}
(All the involved infinite products converge by 
Propositions~\ref{gamma} and~\ref{for-convergence}.(iii).)

Hence
$$
\prod_{n \geq 1} \left(\frac{dn}{dn+1}\right)^{\xi^{(d)}(n)}
= \frac{1}{d} \prod_{n \geq 1} \left(\frac{dn}{dn+1}\right)^{(-1)^n} 
= \ \frac{d+1}{d^2} \prod_{n \geq 2} \left(\frac{dn}{dn+1}\right)^{(-1)^n}.
$$
Thus \begin{align*}
\prod_{n \geq 1} \left(\frac{dn}{dn+1}\right)^{\xi^{(d)}(n)}
&=
\frac{d+1}{d^2} \prod_{n \geq 1}\left(\left(\frac{2dn}{2dn+1}\right)
\left(\frac{2dn+d+1}{2dn+d}\right)\right) \\
&= 
\frac{d+1}{d^2} \prod_{n \geq 1} \left(\left(\frac{2n}
{2n+1}\right)\left(\frac{2dn+d+1}{2dn+1}\right)\right) \\
&=
\frac{d+1}{d^2} \prod_{n \geq 1} 
\left(\left(\frac{2n}{2n+1}\right)\left(\frac{4dn+2d+2}{4dn+2}\right)\right) \\
&=
\frac{1}{2d} \varpi_{2d} \ \ \ \text{(using~(\ref{main}))}.
\end{align*}
\end{proof}

\begin{remark}
The case $d=2$ gives the result of 
\cite[Ex. p.~100]{Allouche}. The case
$d=1$ gives Wallis formula, since for $d=1$ the definition 
of $\xi^{(d)}(n)$ boils down to $\xi^{(1)}(n) = (-1)^n$ for
all $n \geq 0$. It would be interesting to know whether
a relation similar to (\ref{main}) exists for $\varpi_{2d+1}$.
\end{remark}

\section{The Gaussian Hecke Character, CM Modular Forms, and the
Muckenhoupt Constant}
\label{sec:gaussian-bridge}

The elliptic curve
\[
E:\;y^2=x^3-x
\]
plays a distinguished role in the arithmetic theory of the
lemniscate. Indeed, the substitution $x=X^{-2}$ transforms the invariant differential according to
\[
\frac{dx}{y}
=
-\frac{2\,dX}{\sqrt{1-X^4}},
\]
and therefore
\[
\int_1^\infty\frac{dx}{\sqrt{x^3-x}}
=
2\int_0^1\frac{dX}{\sqrt{1-X^4}}
=
\varpi,
\]
where
\[
\varpi
=
2\int_0^1\frac{dX}{\sqrt{1-X^4}}
=
\frac{\Gamma(\frac14)^2}{2\sqrt{2\pi}}
\]
is the lemniscatic constant. For this reason, \(E\) is traditionally
called the \emph{lemniscatic elliptic curve}.

The curve \(E\) also admits a particularly simple analytic
description. Let
\[
E_i
=
\mathbb C/(\mathbb Z+i\mathbb Z).
\]
Both \(E\) and \(E_i\) have \(j\)-invariant \(1728\), and hence $E(\mathbb C) \cong E_i$. Equivalently, \(E\) is an algebraic model of the complex torus
associated with the square lattice. In particular,
\[
\operatorname{End}_{\mathbb C}(E)
\cong
\mathbb Z[i],
\]
so that \(E\) has complex multiplication by the ring 
of integers $O_K=\mathbb Z[i]$ of the Gaussian field 
$K=\mathbb Q(i)$. Thus the lemniscatic constant occurs naturally as a period of a
Gaussian CM elliptic curve.

\subsection{The Gaussian Hecke character}


The theory of complex multiplication
\cite[Chapter II, Section 9]{SilvermanAT}
associates with the elliptic curve $E$ an algebraic
Hecke character
\[
\psi:I_K(\mathfrak f)\longrightarrow \mathbb C^\times
\]
of the Gaussian field $K=\mathbb Q(i)$, of infinity
type $1$ and conductor
\[
\mathfrak f=(2+2i)=((1+i)^3).
\]
Here $I_K(\mathfrak f)$ denotes the group of fractional
ideals of $K$ relatively prime to $\mathfrak f$.
The character is characterized by
\[
\psi((\alpha))=\alpha
\qquad
\text{whenever }
\alpha\equiv 1\pmod{\mathfrak f}.
\]
In particular, the associated Hecke $L$-function is
\[
L(\psi,s)
=
\sum_{\substack{\mathfrak a\subseteq\mathbb Z[i]\\
(\mathfrak a,\mathfrak f)=1}}
\frac{\psi(\mathfrak a)}{N(\mathfrak a)^s},
\qquad \Re(s)>\frac32.
\]
Its Hecke \(L\)-series is
\[
L(\psi,s)
=
\sum_{\substack{\mathfrak a\subset\mathcal O_K\\
                 (\mathfrak a,\mathfrak f)=1}}
\frac{\psi(\mathfrak a)}
     {N(\mathfrak a)^s},
\]
or equivalently, in its half-plane of absolute convergence,
\[
L(\psi,s)
=
\prod_{\mathfrak p\nmid\mathfrak f}
\left(
1-\psi(\mathfrak p)N(\mathfrak p)^{-s}
\right)^{-1}.
\]

A theorem of Deuring identifies the Hasse--Weil \(L\)-function of \(E\) with the Hecke \(L\)-function attached to \(\psi\); see Silverman \cite[Ch.~II, \S 10]{SilvermanAT},
 \[ L(E,s)=L(\psi,s). \]
The normalized weight-two newform associated with \(E\) is
\[
f_{32}(\tau)
=
\eta(4\tau)^2\eta(8\tau)^2
=
\sum_{n\geq1}a_nq^n,
\qquad
q=e^{2\pi i\tau}.
\]
Thus, in the arithmetic normalization used here,
\[
L(E,s)=L(f_{32},s)=L(\psi,s).
\]

The Fourier coefficients of \(f_{32}\) reflect the decomposition of
primes in \(\mathbb Q(i)\). If \(p\equiv1\pmod4\), then
\[
p=\mathfrak p\overline{\mathfrak p}
\]
in \(\mathbb Z[i]\). Choosing a generator
\[
\pi=x+iy
\]
compatible with the Hecke character, one has
\[
p=\pi\overline{\pi}=x^2+y^2
\]
and
\[
a_p
=
\psi(\mathfrak p)
+
\overline{\psi(\mathfrak p)}
=
\pi+\overline{\pi}
=
2x.
\]
If \(p\equiv3\pmod4\), then \(p\) is inert in \(\mathbb Q(i)\), and
\[
a_p=0.
\]
Thus the Fourier coefficients of \(f_{32}\) are governed by the
splitting behavior of primes in the Gaussian field.

\subsection{The weight-three CM modular form}

The square of the same Hecke character gives rise to the weight-three
CM modular form
\[
g(\tau)
=
\eta(4\tau)^6
=
\sum_{n\geq1}b_nq^n.
\]
More precisely,
\[
L(g,s)=L(\psi^2,s)
\]
in the arithmetic normalization.

At a split prime
\[
p=\pi\overline{\pi}=x^2+y^2,
\qquad
\pi=x+iy,
\]
the corresponding Fourier coefficient is
\[
\begin{aligned}
b_p
&=
\psi(\mathfrak p)^2
+
\overline{\psi(\mathfrak p)^2}
\\
&=
\pi^2+\overline{\pi}^{\,2}
\\
&=
(x+iy)^2+(x-iy)^2
\\
&=
2(x^2-y^2).
\end{aligned}
\]
At an inert prime \(p\equiv3\pmod4\), one has
\[
b_p=0.
\]
For example,
\[
5=1^2+2^2,
\]
and hence
\[
b_5=2(1-4)=-6,
\]
in agreement with
\[
\eta(4\tau)^6
=
q-6q^5+9q^9+10q^{13}-30q^{17}+\cdots.
\]

The two eta-products therefore arise from the same arithmetic source:
\[
f_{32}
\longleftrightarrow
\psi,
\qquad
g
\longleftrightarrow
\psi^2.
\]
The passage from the weight-two form \(f_{32}\) to 
the weight-three form \(g\) is the modular-form 
counterpart of the passage from the Gaussian Hecke 
character \(\psi\) to its square.

\subsection{The theorem of Li--Long--Tu}

The relation between the critical values of these two 
CM modular forms was established explicitly by 
Li, Long, and Tu. We record the result in
the normalization required here.

\begin{theorem}[Li--Long--Tu \cite{LiLongTu}]
\label{thm:li-long-tu}
Let
\[
f_{32}(\tau)
=
\eta(4\tau)^2\eta(8\tau)^2
\]
and
\[
g(\tau)
=
\eta(4\tau)^6.
\]
Then
\begin{equation}\label{eq:LLT-quadratic-relation}
2L(f_{32},1)^2
=
L(g,2).
\end{equation}
Moreover,
\begin{equation}\label{eq:LLT-weight-two}
L(f_{32},1)
=
2^{-7/2}
B\!\left(\frac14,\frac14\right),
\end{equation}
and consequently
\begin{equation}\label{eq:LLT-weight-three}
L(g,2)
=
\frac1{64}
B\!\left(\frac14,\frac14\right)^2.
\end{equation}
\end{theorem}

Since
\[
B\!\left(\frac14,\frac14\right)
=
\frac{\Gamma(\frac14)^2}{\Gamma(\frac12)}
=
\frac{\Gamma(\frac14)^2}{\sqrt{\pi}},
\]
Theorem~\ref{thm:li-long-tu} gives
\begin{equation}\label{eq:L-g-gamma}
L(g,2)
=
\frac{\Gamma(\frac14)^4}{64\pi}.
\end{equation}
Similarly,
\begin{equation}\label{eq:L-f-gamma}
L(f_{32},1)
=
\frac{\Gamma(\frac14)^2}{8\sqrt{2\pi}}.
\end{equation}

The classical singular-value evaluation
\[
K\!\left(\frac1{\sqrt2}\right)
=
\frac{\Gamma(\frac14)^2}{4\sqrt{\pi}}
\]
transforms \eqref{eq:L-g-gamma} into
\begin{equation}\label{eq:L-g-K}
L(g,2)
=
\frac14
K\!\left(\frac1{\sqrt2}\right)^2.
\end{equation}
Moreover,
\[
\varpi
=
\sqrt2\,
K\!\left(\frac1{\sqrt2}\right),
\]
and therefore
\begin{equation}\label{eq:L-values-varpi}
L(f_{32},1)=\frac{\varpi}{4},
\qquad
L(g,2)=\frac{\varpi^2}{8}.
\end{equation}

\medskip
\noindent
{\it Thus the critical values of both CM modular forms are 
governed by the same lemniscatic period.}

\subsection{From the Muckenhoupt constant to a CM 
modular \texorpdfstring{$L$}{L}-value}

The preceding formulas admit a direct interpretation in terms of the
Muckenhoupt constant. By
Theorem~\ref{thm:muckenhoupt-mumford},
\begin{equation}\label{eq:muckenhoupt-K}
-\varphi\!\left(\frac12,0\right)
=
K\!\left(\frac1{\sqrt2}\right)^2.
\end{equation}
Combining \eqref{eq:muckenhoupt-K} with
\eqref{eq:L-g-K} immediately yields the following result.

\begin{theorem}[The Gaussian bridge]
\label{thm:gaussian-bridge}
With the normalizations used in this paper,
\begin{equation}\label{eq:gaussian-bridge}
-\varphi\!\left(\frac12,0\right)
=
4L\!\left(\eta(4\tau)^6,2\right).
\end{equation}
Equivalently, in terms of the Gaussian Hecke character,
\[
-\varphi\!\left(\frac12,0\right)
=
4L(\psi^2,2).
\]
\end{theorem}

\begin{proof}
By Theorem~\ref{thm:muckenhoupt-mumford},
\[
-\varphi\!\left(\frac12,0\right)
=
K\!\left(\frac1{\sqrt2}\right)^2.
\]
On the other hand, Theorem~\ref{thm:li-long-tu} gives
\[
L\!\left(\eta(4\tau)^6,2\right)
=
\frac14
K\!\left(\frac1{\sqrt2}\right)^2.
\]
Therefore
\[
-\varphi\!\left(\frac12,0\right)
=
4L\!\left(\eta(4\tau)^6,2\right).
\]
Since
\[
L\!\left(\eta(4\tau)^6,s\right)
=
L(\psi^2,s),
\]
the equivalent Hecke-character formulation follows.
\end{proof}

In terms of the lemniscatic period, the theorem may also be written as
\[
-\varphi\!\left(\frac12,0\right)
=
\frac{\varpi^2}{2},
\qquad
L\!\left(\eta(4\tau)^6,2\right)
=
\frac{\varpi^2}{8}.
\]
The factor \(4\) in \eqref{eq:gaussian-bridge} is therefore entirely a
matter of normalization: the Muckenhoupt constant is the full square
of the complete lemniscatic elliptic integral, whereas the modular
\(L\)-value is one quarter of that square.

\subsection{The torsion point and the Eisenstein--Kronecker value}

The geometric meaning of the Gaussian bridge deserves emphasis. The
CM point
\[
i\in\mathfrak H
\]
determines the Gaussian elliptic curve
\[
E_i
=
\mathbb C/(\mathbb Z+i\mathbb Z).
\]
The quantity appearing in the Muckenhoupt problem is not attached
merely to \(E_i\), but to the pair
\[
(E_i,t),
\qquad
t=\frac12\in E_i[2].
\]
Indeed,
\[
\frac12\notin\mathbb Z+i\mathbb Z,
\qquad
2\cdot\frac12=1\in\mathbb Z+i\mathbb Z,
\]
so that \(1/2\) is a nontrivial point of order \(2\) on \(E_i\).
The full two-torsion subgroup is
\[
E_i[2]
=
\left\{
0,\frac12,\frac{i}{2},\frac{1+i}{2}
\right\}
\pmod{\mathbb Z+i\mathbb Z}.
\]

It is important to distinguish the modular point \(i\) from the
torsion point \(1/2\). The point
\[
i\in\mathfrak H
\]
determines the isomorphism class of the elliptic curve \(E_i\), whereas
\[
\frac12\in E_i[2]
\]
is a point on that elliptic curve. Thus the natural arithmetic datum in
the present problem is not the CM point alone, but the CM elliptic curve
together with a distinguished nontrivial two-torsion point.

The point
\[
t=\frac12
\]
determines the finite character of the Gaussian lattice
\[
\chi_t(m+ni)
=
e^{2\pi i mt}
=
(-1)^m.
\]
Consequently, the relevant Eisenstein--Kronecker value is
\begin{equation}\label{eq:EK-half-i}
\mathcal K_2\!\left(\frac12,i\right)
=
\sum_{(m,n)\ne(0,0)}
\frac{(-1)^m}{(m+ni)^2}.
\end{equation}
The sign \((-1)^m\) is therefore not an incidental feature of the
lattice sum. It is precisely the finite character determined by the
two-torsion point \(t=1/2\).
%
%
%
The preceding identities reveal a remarkable connection between harmonic analysis and the arithmetic of complex multiplication. The Gaussian elliptic curve \(E_i=\mathbb C/(\mathbb Z+i\mathbb Z)\), together with the torsion point \(1/2\), gives rise to an Eisenstein–Kronecker value that can be expressed in terms of the lemniscatic period \(K(1/\sqrt2)\). The CM point determines the underlying elliptic curve and its Hecke character, while the torsion point accounts for the finite character entering the Eisenstein–Kronecker sum. The same period also appears in the critical value of the weight-three CM modular form \(\eta(4\tau)^6\), leading to the identity
\[
-\varphi\left(\frac12,0\right)
=K\left(\frac1{\sqrt2}\right)^2
=4L\left(\eta(4\tau)^6,2\right).
\]
Thus, a constant arising naturally as the norm of a discrete pseudodifferential operator admits an entirely arithmetic interpretation through the special values of a modular \(L\)-function. What begins as a problem in harmonic analysis ultimately leads to the geometry of the Gaussian elliptic curve and the arithmetic of the lemniscate, with the Dedekind eta function providing the link between these seemingly distant settings.

\end{document}